\documentclass{article}
\usepackage[a4paper, left=3cm, right=3cm, top=3cm, bottom=3cm]{geometry}

\usepackage{graphicx} 

\usepackage{amsmath}
\usepackage{amsthm}
\usepackage{booktabs}
\usepackage{caption}
\usepackage{siunitx}
\usepackage{amsmath}
\usepackage{adjustbox}
\usepackage{amssymb}
\usepackage{subcaption}
\usepackage{algorithm}
\usepackage{enumitem}
\usepackage{multirow}
\usepackage{hyperref}
\usepackage{makecell}

\newtheorem{theorem}{Theorem}
\newtheorem{lemma}{Lemma}

\newtheorem{definition}{Definition}

\usepackage{bm}
\usepackage{amsfonts,amssymb}
\usepackage{mathrsfs}
\usepackage{rotating}
\usepackage{overpic}
\usepackage{xcolor}

\DeclareMathOperator*{\argmin}{arg\,min}

\DeclareMathOperator{\TV}{TV}
\DeclareMathOperator{\ATV}{ATV}
\DeclareMathOperator{\WATV}{WATV}
\DeclareMathOperator{\BV}{BV}

\DeclareMathOperator{\divv}{div}

\newcommand{\RR}{\mathbb{R}}
\newcommand{\wrightarrow}{\rightharpoonup}

\begin{document}

\title{Edge-enhancing template-based CT reconstruction with $L^1$-Wasserstein distance and weighted anisotropic total variation
}

\author{
	\normalsize
	Yiming Gao\footnotemark[1] \quad
	Yuchao Guan\footnotemark[2] 
}

\renewcommand{\thefootnote}{\fnsymbol{footnote}}

\footnotetext[1]{School of Mathematics,  Nanjing University of Aeronautics and Astronautics, Nanjing 210016, China, email: gaoyiming@nuaa.edu.cn}

\footnotetext[2]{School of Mathematics,  Nanjing University of Aeronautics and Astronautics, Nanjing 210016, China, email: sx2408045@nuaa.edu.cn}


\date{}
\maketitle

\begin{abstract}
To mitigate image degradation in sparse-view CT reconstruction, template-based reconstruction models have attracted increasing attention in recent years. In this work, we propose a template-based CT reconstruction model based on the $L^1$-Wasserstein distance, combined with a weighted anisotropic total variation (WATV) regularizer to better preserve edge structures. We further establish the existence and stability of solutions to the proposed model and develop an efficient numerical algorithm that handles the WATV term via an alternating update strategy for the weights and reconstruction. Unlike template-based approaches built on the large deformation diffeomorphic metric mapping (LDDMM) framework, our model transfers template information via the $L^1$-Wasserstein distance between the reconstruction and the template, and therefore does not require the template and the target image to be diffeomorphic. The proposed method demonstrates robustness even when topological discrepancies exist between the template and target images. In addition, compared with prior CT reconstruction models using the $L^2$-Wasserstein distance, our formulation decouples the variables, thereby providing substantial computational benefits. Experimental results show that the proposed model achieves high-quality image reconstruction and enhanced edge preservation compared to existing template-based variational models in sparse-view CT settings for piecewise constant images.
\end{abstract}



\section{Introduction}
X-ray computed tomography (CT) plays a crucial role in clinical diagnosis, but full-angle acquisition requires long scan times and results in substantial radiation exposure \cite{einstein2007estimating}. A natural strategy to reduce the dose is to decrease the number of projection angles, thereby accelerating data acquisition. However, when the sampling becomes sparse, traditional methods—such as filtered backprojection (FBP) \cite{feldkamp1984practical, katsevich2002theoretically} and algebraic reconstruction techniques (ART) \cite{andersen1984simultaneous, gordon1970algebraic, jiang2003convergence}—fail to deliver reliable results, often producing severe artifacts due to data insufficiency. This limitation was discussed in \cite{krishnan2015microlocal} by micro-local analysis, which has driven extensive recent research aimed at improving reconstruction quality in sparse-view CT.

From a mathematical perspective, the task of CT reconstruction is to solve a linear inverse problem, that is, to recover the target image $u \in X$ from the measured data $f \in Y$, where $X$ and $Y$ are  suitable Banach and Hilbert spaces, respectively. The system model can be written as
\begin{equation}\label{Kuf}
    Ku + \delta = f,
\end{equation}
where $K : X \to Y$ denotes the forward projection operator (e.g., sparse angle Radon transform with parallel beam geometry) and $\delta \in Y$ is the additive noise or measuring error. In the sparse-view setting, this problem becomes highly underdetermined (the null space of $K$ is nonempty), and thus admits infinitely many solutions. To extract a physically meaningful reconstruction from these candidates, prior knowledge is incorporated into the model as a regularization. Consequently, the reconstruction problem is typically formulated as the following regularized variational problem:
\begin{equation}\label{regu-Kuf}
\min_{u\in X} \mathcal{R}(u) + \frac{r}{2}\|Ku - f\|_Y^2,
\end{equation}
where the regularization term ${ \mathcal{R}(u)}$ encodes prior characteristics of the image, and $r > 0$ balances the data fidelity term and the regularization term. Among various regularization strategies, total variation (TV) \cite{ROF} is widely employed in CT reconstruction tasks \cite{sidky2006accurate,sidky2008image,ritschl2011improved,tian2011low} due to its superior edge-preserving capability.  Let \(\Omega \subset \mathbb{R}^{2}\) be a bounded Lipschitz domain, and for $u\in L^1(\Omega)$, the isotropic total variation is defined as
\begin{equation}\label{TV}
	|u|_{\TV} := \sup \Big\{\int_{\Omega} u\divv\varphi \mathrm{d}x \bigm| \varphi \in C^1_c(\Omega;\RR^2), \|\varphi\|_{2,\infty}\leq 1\},
\end{equation}
where $\|\varphi\|_{2,\infty}=\text{ess}\sup_{x\in\Omega} \sqrt{\varphi^2_1(x)+\varphi^2_2(x)}$. 
The space
\[
\BV(\Omega)=\{u\in L^1(\Omega)\bigm| |u|_{\TV}<\infty\}
\]
equipped with the norm $|u|_{\BV}=\|u\|_1+|u|_{\TV}$ is a Banach space, called the space of functions with bounded variation. It, in general, tends to induce staircase artifacts in smooth regions and may over-smooth high-frequency corner details in terms of its rotational invariance property. As a variant, anisotropic total variation (ATV) was first introduced in \cite{esedoglu2004decomposition} which is defined as
\begin{equation}\label{ATV}
|u|_{\ATV} := \sup \Big\{\int_{\Omega} u\divv\varphi \mathrm{d}x \bigm| \varphi \in C^1_c(\Omega;\RR^2), \|\varphi_i\|_\infty\leq 1, \text{for $i=1,2$}\},
\end{equation}
where $\|\varphi_i\|_{\infty}=\text{ess}\sup_{x\in\Omega} |\varphi_i(x)|$. By imposing independent sparsity constraints on horizontal and vertical gradients, ATV is able to produce sharp corners, and its anisotropic property contributes good performance in limited-angle CT reconstruction \cite{chen2013limited,huang2018scale,zhang2021directional}. Recently, \cite{holler2024exact} investigated the ability of ATV regularization to achieve exact, noise-free reconstruction of piecewise constant images under limited Fourier measurements. To further enhance the edge-preserving property, weighted total variation (WTV) was systematically investigated, where spatially varying weights are adapted according to local gradients \cite{jalalzai2014discontinuities,morotti2026adaptive,athavale2017weighted,el2010weighted,hintermuller2017analytical,liu2012adaptive,wang2018new}. In \cite{jalalzai2014discontinuities} and \cite{hintermuller2017analytical}, the authors discussed some properties of solutions of WTV denoising problems, for example, the influence of weight functions on the formation of discontinuities.  In \cite{hintermuller2017optimalpart1,hintermuller2017optimalpart2}, the authors proposed an automated choice rule for the weight function by the duality-based bilevel optimization framework. Also, in \cite{athavale2017weighted}, the authors analyze a WTV regularized model for vortex density models. Some extensions of WTV can be found in \cite{hintermuller2018function,pragliola2023and} and the references therein. As one can see, the above regularization term $\mathcal R(u)$ typically represents image structures in the gradient domain, exploiting gradient sparsity to recover edges. Moreover, it is not the only method that enables sparse priors; multiscale feature domains such as wavelets \cite{mallat1999wavelet,daubechies1992ten,wang2017wavelet}, curvelets \cite{candes2006fast,starck2002curvelet,frikel2013sparse, wieczorek2015x}, and framelets \cite{daubechies2003framelets,zhan2016ct,choi2016limited} are also widely used to construct sparsity-based regularization models. 

\begin{figure}[!htbp]
\centering
\begin{minipage}{0.5\textwidth}
    \includegraphics[width=\textwidth]{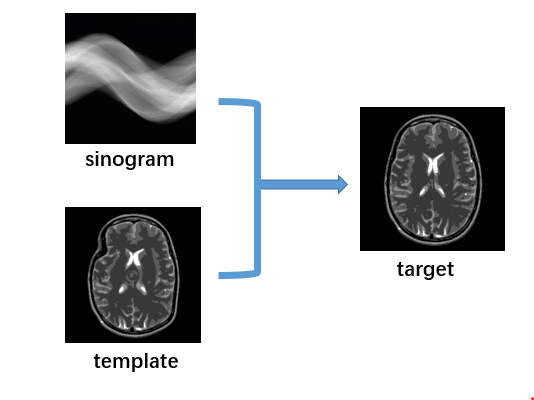}
\end{minipage}
\caption{Template-based reconstruction. The target is reconstructed by the projection data (sinogram) and the given template.
}
\label{fig:example}
\end{figure}

Although gradient-based or other sparsity-driven regularization methods behave more stable than conventional FBP and ART methods in sparse-view CT reconstruction, they often underutilize  additional structural information. If  a template is given, it can provide structural prior knowledge, thereby substantially improving reconstruction quality. As shown in Figure \ref{fig:example}, the aim of template-based reconstruction is to incorporate the template prior into the reconstruction procedure. The template may exhibit some deformation relative to the target image. In this paper, we define them to maintain the same topology if they are diffeomorphic, and to change topology if they are not. The work in \cite{chen2018indirect} discussed an large deformation diffeomorphic metric mapping (LDDMM) based indirect registration framework, where smoothness of the velocity field (the instantaneous direction and speed of deformation) is enforced via a reproducing kernel Hilbert space (RKHS) with smooth kernels such as Gaussian kernel. Similarly, the template-based image reconstruction (TBIR) method \cite{lang2020template}, designed for sparse-view CT, employs LDDMM with high-order differential operators (e.g., curvature and diffusion) to regularize velocity field rather than RKHS kernel. Moreover, \cite{gris2019incorporation} introduced a deformation-module-based framework that overcomes the limitations of unstructured LDDMM approaches by integrating specific deformation priors to constrain diffeomorphic transformations. Both approaches, however, depend on the template topology, and their performance degrades when the template and target exhibit significant topological differences. This limitation is partially mitigated by methods that account for non-geometric intensity variations, such as metamorphosis or source term estimation. \cite{gris2020image} extended the LDDMM framework to incorporate intensity evolution, and \cite{neumayer2024template} introduced a source term to handle topological inconsistencies. An alternative template-based strategy is to employ the optimal transport (OT), which incorporates Wasserstein-type distances between the template and the unknown image into the reconstruction functional. For instance, \cite{gao2023template} proposed a variational model based on the $L^2$-Wasserstein distance with a total generalized variation (TGV) regularizer \cite{bredies2010total}. This approach does not require topological consistency between the template and the target, offering greater flexibility, and it forms the basis of our current research. For the rapid developments in optimal transport theory and efficient numerical solvers, see \cite{li2018parallel,jacobs2019solving,gangbo2019unnormalized,bredies2020optimal,bredies2022generalized} and the references therein. 

Based on the above discussion, this paper proposes a variational reconstruction model that combines the $L^1$-Wasserstein distance with a WATV regularization term, and designs an efficient algorithm to solve it. The main contributions of this paper are summarized as follows:

\begin{itemize}
    \item \textbf{Robustness to topology change.} 
    The proposed model exhibits low sensitivity to the choice of template image. In contrast to LDDMM-based approaches \cite{chen2018indirect,lang2020template}, it maintains stable and accurate reconstruction performance even when the template undergoes topological changes.

    \item \textbf{Computational efficiency.} 
    Compared to the method described in \cite{gao2023template}, the proposed $L^1$-Wasserstein-based model significantly reduces computational cost (see Table \ref{tab:wasserstain_compare}). By eliminating variable coupling, this alternative simplifies the optimization process and the related subproblem can be efficiently solved via a shrinkage operator.

    \item \textbf{Enhanced edge preservation.} 
    By incorporating the WATV regularization term, the proposed model is capable of preserving sharp edges adaptively while suppressing reconstruction artifacts for piecewise constant images. This leads to a superior structure enhancement compared to conventional TV-based model.
\end{itemize}

The rest of this paper is organized as follows. Section 2 provides a brief overview of related works and the necessary mathematical background. In Section 3, we propose our model and present the relevant theoretical analysis, including the existence and stability of the minimizer. Section 4 presents a discretization scheme using centered and staggered grids, as well as the algorithm for solving the proposed model. Experimental results are reported in Section 5, including noise-free and noisy cases, and cases with topological changes in the template image. Finally, Section 6 concludes the paper.

\section{Related works and preliminaries}
In this section, we first review related works on template-based reconstruction methods, and then provide basic introductions to weighted anisotropic TV and the $L^{1}$-Wasserstein distance. 
\subsection{Related works}

In general, template-based approaches assume the existence of a template image $\mu_0$, which provides prior structural information to constrain reconstruction of the target image according to a specific guiding principle. We briefly review three representative template-based reconstruction models: LDDMM, TBIR, and OT-TGV. In this paper, we note that if the template and target images are diffeomorphic, we say that they maintain the same topology; otherwise, there is a topology change.

\paragraph{LDDMM:}
In \cite{chen2018indirect}, Chen et al.\ propose an indirect registration model based on the LDDMM framework, which can be regarded as template-based reconstruction. The problem is formulated as
\[
\begin{aligned}
	\min_{(\rho,\bm{v})} &\quad \frac{\alpha}{2}\int_0^1\|\bm v(t,\cdot)\|^2_\mathcal{V}\mathrm{d}t+\frac{1}{2}\|K\rho(1,\cdot)-f\|_Y^2,\\
	\text{s.t.}\quad 
	&\partial_t\rho + \mathrm{div}(\rho \bm v)  = 0,\\
	&\rho(0,\cdot) = \mu_0,
\end{aligned}
\]
where $\rho:[0,1]\times\Omega\to\RR$, $\bm{v}:[0,1]\times\Omega\to\RR^2$ are the density and velocity, respectively, and $\mathcal{V}$ is an admissible Hilbert space embedded in $C_0^1(\Omega)$. Note that $\mu_0$ is the template and the final density $\rho(1,\cdot)$ is the target reconstruction image. The continuity equation can alternatively be replaced by the transport equation 
$\partial_t\rho + \bm v\cdot \nabla\rho = 0$ (optical flow constraint \cite{burger2018variational}). Moreover, the authors select $\mathcal{V}$ as a reproducing kernel Hilbert space with a symmetric and positive-definite reproducing kernel.  This regularizes the vector field to be smooth, thus guaranteeing diffeomorphic deformations.

\paragraph{TBIR:}
In \cite{lang2020template}, Lang et al.\ introduce a template-based reconstruction model in which the admissible velocity field is regularized via a differential operator \(B\). Their formulation reads
\[
\begin{aligned}
	\min_{(\rho,\bm v)} &\quad 
	\frac{\alpha}{2}\int_0^1\int_\Omega \|B\bm v\|^2\,\mathrm{d}x\,\mathrm{d}t+\frac{1}{2}\|K\rho(1,\cdot)-f\|_Y^2,\\
	\text{s.t.}\quad 
	&\partial_t\rho + \mathrm{div}(\rho \bm v) = 0,\\
	&\rho(0,\cdot) = \mu_0,
\end{aligned}
\]
The introduction of \(B\) guarantees the smoothness of $\bm{v}$ and, consequently, the topology-preserving property.  In practice, the paper chooses it, for example, as a curvature or diffusion operator. Note that the continuity equation can also be replaced by the transport equation.

\paragraph{OT-TGV:}
In \cite{gao2023template}, the authors propose a model combining the $L^2$-Wasserstein distance with second-order TGV:
\[
\begin{aligned}
	\min_{(\rho,\bm v)} &\quad 
	\int_0^1\!\int_\Omega \frac{\rho |\bm v|^2}{2}\,\mathrm{d}x\,\mathrm{d}t
	+ \mathrm{TGV}_{\alpha,\beta}^2(\rho(1,\cdot))+ \frac{r}{2}\|K\rho(1,\cdot)-f\|_Y^2,\\
	\text{s.t.}\quad 
	&\partial_t\rho + \mathrm{div}(\rho \bm v) = 0,\\
	&\rho(0,\cdot) = \mu_0.
\end{aligned}
\]
Note that the first term is called the Benamou-Brenier energy \cite{benamou2000computational}, which is the dynamical formulation of optimal transport involving the pair density $\rho$ and velocity $\bm{v}$. As shown in \cite{benamou2000computational}, the infimum of Benamou-Brenier energy is equivalent to the $L^2$-Wasserstein distance. Unlike LDDMM and TBIR, this model is not restricted to diffeomorphic deformations of the template and, therefore, does not require the template and target to share the same topology. In this paper, we modify the formulation to use the $L^{1}$-Wasserstein distance, which can accelerate computation, and incorporate the weighted anisotropic TV to enhance edge-preserving capability. 

\subsection{Preliminaries}
In this subsection, we provide the definition of the weighted anisotropic TV, used to regularize the final unknown state (the image to be reconstructed), and the $L^{1}$-Wasserstein distance, which regularizes the similarity between the template and the target. 

Let \(\Omega \subset \mathbb{R}^{2}\) be a bounded Lipschitz domain. In this paper, we focus on the weighted anisotropic total variation \cite{hintermuller2017optimalpart1}, which holds
\begin{equation}\label{WATV}
\begin{aligned}
|u|_{\WATV} := \sup \Big\{\int_{\Omega} u\divv\varphi \mathrm{d}x \enspace \big| \enspace \varphi \in C^1_c(\Omega;\RR^2), |\varphi_i(x)|\leq \alpha_i(x), \text{for all $x\in\Omega$ and $i=1,2$}\}.
\end{aligned}
\end{equation}
The weight $\alpha_i(x)$ is spatially varying and generally related to the image gradient, penalizing less at image edges and more in smooth regions. In this paper, we assume that $\alpha_i(x)\in C(\overline{\Omega})$ with $\alpha_i(x)>0$.

\begin{lemma}\label{lemma:equi_tv_watv}
	Let $ u \in L^1(\Omega)$ and $\alpha_i(x)\in C(\overline{\Omega})$ with $\alpha_i(x)>0$, for $i=1,2$, then there exist constants  $0<c<C<\infty$, such that
	\begin{equation*}
	c|u|_{\TV}\leq |u|_{\WATV} \leq C |u|_{\TV}.
	\end{equation*}
\end{lemma}

Denote the space of non-negative densities \(\mathcal{P}(\Omega)\) by

\[
\mathcal{P}(\Omega) := \{\mu \in L^{1}(\Omega) \mid \mu(x) \geq 0\}.
\]
Given two densities \(\mu_{0}, \mu_{1} \in \mathcal{P}(\Omega)\), we define the $L^{1}$-Wasserstein distance \cite{gangbo2019unnormalized,lee2021generalized} as follows.

\begin{definition}[$L^{1}$-Wasserstein distance]
	  Define the $L^{1}$-Wasserstein distance \(W_{1} : \mathcal{P}(\Omega) \times \mathcal{P}(\Omega) \rightarrow \mathbb{R}\) by
	\[
	W_{1}(\mu_{0}, \mu_{1}) = \inf_{(\rho,\bm{v})} \int_{0}^{1} \int_{\Omega} |\bm{v}(t, x)| \rho(t, x)\mathrm{d}x\mathrm{d}t, 
	\]
	such that the dynamical constraint, i.e., the continuity equation, holds
	\[
	\partial_{t} \rho(t, x) + \mathrm{div} (\rho(t, x) \bm{v}(t, x)) = 0, \quad \rho(0, x) = \mu_{0}(x), \quad \rho(1, x) = \mu_{1}(x).
	\]
\end{definition}
Note that by assuming $\rho\geq0$ and letting $\bm{m}=\rho\bm{v}$, the above $L^{1}$-Wasserstein distance can be formulated as
\begin{equation}\label{L1Wass}
W_{1}(\mu_{0}, \mu_{1}) = \inf_{(\rho,\bm{m})} \int_{0}^{1} \int_{\Omega} |\bm{m}(t, x)| \mathrm{d}x\mathrm{d}t 
\end{equation}
such that 
\[
\partial_{t} \rho(t, x) + \mathrm{div}( \bm{m}(t, x) )= 0, \quad \rho(0, x) = \mu_{0}(x), \quad \rho(1, x) = \mu_{1}(x).
\]

\section{The proposed model}

In this section, we begin deriving our proposed model, in which the final state $\rho(1,\cdot)$ of dynamic optimal transport \eqref{L1Wass} is not given and is treated as an inverse problem \eqref{Kuf}. In other words, the initial state $\mu_0$ is utilized as the template for $\rho(1,\cdot)$ through optimal transport. To derive a model for piecewise constant images, we also naturally introduce the WATV to regularize the reconstructed $\rho(1,\cdot)$. Meanwhile, we provide a preliminary theoretical analysis, for instance, the existence of minimizers and their stability to our model. 

Assume that the template $\mu_0\in L^\infty(\Omega)\cap \BV(\Omega)$.
The general associated model for CT reconstruction inverse problem is given by
\begin{equation}\label{generalmodel}
	\min_{(\rho,\bm{m})\in D_M} \Big\{ \mathcal{G}(\rho,\bm{m}):=\int_{0}^{1} \int_{\Omega} |\bm{m}(t,x)| \mathrm{d}x\mathrm{d}t +|\rho(1,\cdot)|_{\WATV} + \frac{r}{2}\|K\rho(1,\cdot)-f\|_{Y}^2 +\frac{\eta}{2}\int_{0}^{1}\|\rho(t,\cdot)\|^2\mathrm{d}t \Big\},
\end{equation}
where $r,\eta>0$ are parameters. The last term is added to impose regularity on $\rho$, and $\eta$ can be chosen as a small value in practice.  The admissible set is defined as
\begin{equation*}
\begin{aligned}
D_M&=\{(\rho,\bm{m})\in L^2(0,1;L^2(\Omega))\times L^2(0,1;L^2(\Omega)^2) \bigm| \rho\geq0, \quad
\|\bm{m}\|_\infty\leq M,\\
 &\quad\int_{0}^1\int_\Omega \rho\partial_t\varphi+\bm{m}\cdot\nabla\varphi \mathrm{d}x\mathrm{d}t+\int_\Omega\mu_0(x)\varphi(0,x)\mathrm{d}x=0,\quad \forall \varphi \in C^\infty_c\big([0,1)\times\overline\Omega\big),
\}
\end{aligned}
\end{equation*}
where $M>0$ is a constant. The last term in $D_M$ is the weak form of the continuity equation with the initial state $\rho(0,\cdot)=\mu_0$ and also includes zero flux boundary condition for momentum $\bm{m}$ on $\partial\Omega$. We further assume that the momentum $\bm{m}$ is bounded. Note that we incorporate $L^{1}$-Wasserstein distance into our proposed model, which indicates that the reconstruction $\rho(1,\cdot)$ possesses certain similarity with $\mu_0$ under this measurement. The choice or generation of a template is challenging in practice; interested readers are referred to \cite{rumpf2009nonlinear,debroux2020variational,joshi2004unbiased} for more details on this topic. In this paper, we assume that $\mu_0$ is given, equipped with an elastic deformation from $\rho(1,\cdot)$. Elastic deformation means that the target image exhibits shape and volume deformations relative to the template, and here we allow small topological changes.


\begin{lemma}\label{lemma:rho_cons}
	Assume $(\rho,\bm{m})\in  L^2(0,1;L^2(\Omega))\times L^2(0,1;L^2(\Omega)^2)$ and $\rho(0,\cdot)=\mu_0\in L^\infty(\Omega)\cap \BV(\Omega)$. If the continuity equation holds in a weak sense, i.e., 
	\begin{equation}\label{eq:ce_weak}
	\int_{0}^1\int_\Omega \rho\partial_t\varphi+\bm{m}\cdot\nabla\varphi \mathrm{d}x\mathrm{d}t+\int_\Omega\mu_0(x)\varphi(0,x)\mathrm{d}x=0,\quad \forall \varphi \in C^\infty_c\big([0,1)\times\overline\Omega\big),
	\end{equation}
	 then we have
	\begin{equation*}
	\int_\Omega\rho(t,x)\mathrm{d}x=\int_\Omega\mu_0(x)\mathrm{d}x, \quad\text{for all $t\in[0,1]$}.
	\end{equation*}
\end{lemma}
This lemma exhibits the mass preservation property of the continuity equation in some sense and can be referred to \cite{bredies2020optimal}.  The next lemma shows the boundedness of $\partial_t \rho$, which benefits the derivation of the weak continuity of $\rho$ in time.

\begin{lemma}\label{lemma:weakconti}
    Let $(\rho,\bm{m})\in D_M$, then we have
    \begin{equation}
        \partial_t \rho \in L^2(0,1;(H^{1}(\Omega))^\ast).
    \end{equation}
    Moreover, $\rho$ has a continuous representative which is continuous in time with respect to the $(H^1(\Omega))^\ast$ norm, i.e., $\rho \in C([0,1]; (H^1(\Omega))^\ast)$.
\end{lemma}

\begin{proof}
    Firstly, we have
    \begin{equation*}
        \int_{0}^1\int_\Omega \partial_t\rho\varphi\mathrm{d}x\mathrm{d}t = \int_{0}^1\int_\Omega\bm{m}\cdot\nabla\varphi \mathrm{d}x\mathrm{d}t,\quad \forall \varphi \in C^\infty_c\big((0,1)\times\overline\Omega\big),
    \end{equation*}
    which leads that
    \begin{equation*}
        \begin{aligned}
            \bigm| \int_{0}^1\int_\Omega \partial_t\rho\varphi\mathrm{d}x\mathrm{d}t \bigm| &= \bigm| \int_{0}^1\int_\Omega\bm{m}\cdot\nabla\varphi \mathrm{d}x\mathrm{d}t \bigm|\\
            & \leq \int_{0}^1\int_\Omega |\bm{m}\cdot\nabla\varphi| \mathrm{d}x\mathrm{d}t\\
            &\leq \int_{0}^1 \|\bm{m}\|_{L^2(\Omega)}\|\nabla\varphi\|_{L^2(\Omega)} \mathrm{d}t\\
            &\leq \sqrt{|\Omega|}M \int_{0}^1 \|\varphi\|_{H^1(\Omega)} \mathrm{d}t\\
            &\leq \sqrt{|\Omega|}M \|\varphi\|_{L^2(0,1;H^1(\Omega))}.
        \end{aligned}
    \end{equation*}
    thus, $\partial_t \rho$ is a linear bounded functional on $L^2(0,1;H^1(\Omega))$, and we conclude
    \begin{equation*}
        \partial_t \rho \in L^2(0,1;(H^{1}(\Omega))^\ast).
    \end{equation*}
    Then, we can further obtain that $\rho \in C([0,1]; (H^1(\Omega))^\ast)$ by embedding theorem.
\end{proof}

In the following, we will show the existence and stability of solutions to our proposed model, and the framework on calculus of variations can refer to the classical book \cite{scherzer2009variational}. 

\begin{theorem}[Existence] \label{theo:existence}
	Let $\alpha_i(x)\in C(\overline{\Omega})$ with $\alpha_i(x)>0$, for $i=1,2$, $\rho(0,\cdot)=\mu_0\in L^\infty(\Omega)\cap \BV(\Omega)$, $f\in Y$ and $K: L^2(\Omega)\to Y$ be linear and continuous, then the minimization problem \eqref{generalmodel}
	\begin{equation*}\label{generalmodel2}
	\min_{(\rho,\bm{m})\in D_M} \mathcal{G}(\rho,\bm{m})
	\end{equation*}
	admits a minimizer.
\end{theorem}
\begin{proof}
	Let $\{(\rho^n,\bm{m}^n)\}\in D_M$ be the minimizing sequences such that
	\begin{equation}\label{energy_bdd}
	\sup_n\int_{0}^{1} \int_{\Omega} |\bm{m}^n| \mathrm{d}x\mathrm{d}t +|\rho^n(1,\cdot)|_{\WATV}  + \frac{r}{2}\|K\rho^n(1,\cdot)-f\|_{Y}^2 +\frac{\eta}{2}\int_{0}^{1}\|\rho^n(t,\cdot)\|^2\mathrm{d}t <C_1,
	\end{equation}
	where $C_1>0$ is a constant. This implies that
	\begin{equation}
	\sup_n \int_{0}^{1}\|\rho^n(t,\cdot)\|^2\mathrm{d}t <C_1.
	\end{equation}
	Then there exists a subsequence  $\{\rho^n\}$ (not relabeled) such that
	\begin{equation*}
	\rho^n \wrightarrow\rho^\ast \quad \text{ weakly in $ L^2(0,1;L^2(\Omega))$},
	\end{equation*}
	by the reflexiveness of $L^2(0,1;L^2(\Omega))$ space. 
    Then by Lemma \ref{lemma:weakconti}, we further obtain 
    \begin{equation*}
	\rho^n(1,\cdot) \wrightarrow\rho^\ast(1,\cdot) \quad \text{ weakly in $(H^1(\Omega))^\ast$}.
	\end{equation*}

    Meanwhile, since $(\rho^n,\bm{m}^n)$ lie in the admissible set $D_M$,  we can obtain that
	\begin{equation*}
	\sup_n\|\bm{m}^n\|_\infty\leq M.
	\end{equation*}
	This implies that there exists a subsequence  $\{\bm{m}^n\}$ (not relabeled) such that
	\begin{equation*}
	\bm{m}^n\wrightarrow\bm{m}^\ast \quad \text{ weakly in $ L^2(0,1;L^2(\Omega)^2)$},
	\end{equation*}
	by the reflexiveness of $L^2(0,1;L^2(\Omega)^2)$ space.
  
    By the assumption $\mu_0\in L^\infty(\Omega)$, $\rho\geq 0$, and the continuous embedding $L^\infty(\Omega)\hookrightarrow L^1(\Omega)$, there exists a constant $C_2>0$ such that
    $$\|\mu_0\|_1=\int_\Omega\mu_0(x)\mathrm{d}x \leq \|\mu_0\|_\infty|\Omega|<C_2.$$
    In addition, we can obtain $\rho^n(0,\cdot)=\mu_0$ and $\rho^n\geq 0$ from $\{(\rho^n,\bm{m}^n)\}\in D_M$.
    These, together with lemma \ref{lemma:rho_cons}, deduce that
    $$\|\rho^n(1,\cdot)\|_1=\int_\Omega \rho^n(1,x) \mathrm{d}x=\int_\Omega \mu_0(x) \mathrm{d}x< C_2.$$  
	Then we can derive that 
	\begin{equation}
	\begin{aligned}
	|\rho^n(1,\cdot)|_{\BV}&\leq \|\rho^n(1,\cdot)\|_1+|\rho^n(1,\cdot)|_{\TV}\\
	&\leq\|\rho^n(1,\cdot)\|_1+\frac{1}{c}|\rho^n(1,\cdot)|_{\WATV}     \\
	&<C_2+\frac{C_1}{c}.
	\end{aligned}
	\end{equation}
	The second to last inequality holds by Lemma \ref{lemma:equi_tv_watv}. Due to the continuous embedding of $\BV(\Omega)\hookrightarrow L^2(\Omega)$, there exists a subsequence $\{\rho^n(1,\cdot)\}$ (not relabeled) such that 
    $$
        \rho^n(1, \cdot) \wrightarrow \tilde \rho^\ast(1, \cdot)  \quad \text{ weakly in } L^2(\Omega).
    $$
    Since the space $L^2(\Omega)$ is continuously embedded into $(H^1(\Omega))^\ast$, the weak convergence in $L^2(\Omega)$ implies the weak convergence in $(H^1(\Omega))^\ast$ to the same limit. By the uniqueness of the weak limit in $(H^1(\Omega))^\ast$, we obtain $\tilde \rho^\ast(1, \cdot)  = \rho^\ast(1, \cdot)$. 
    
    Next, we need to prove that $D_M$ is weakly closed. Since the sets $\{\rho\in L^2(0,1;L^2(\Omega))\mid \rho\geq 0\}$ and $\{\bm{m}\in L^2(0,1;L^2(\Omega)^2)\mid \|\bm{m}\|_\infty\leq M\}$ are convex and strongly closed, they are also weakly closed. Together with the weak form of continuity equation, we can get the weakly closedness of $D_M$. Then, we achieve that $(\rho^\ast,\bm{m}^\ast)\in D_M$.
	
   Finally, by the weakly lower semicontinuity of norms and  WATV, $(\rho^\ast,\bm{m}^\ast)$ has to be a minimizer.

\end{proof}

Next, we will show that the minimizer of our minimization problem \eqref{generalmodel} is (weakly) continuous with respect to perturbations of the data $f$.
Firstly, we adopt the following notation:
\begin{equation}\label{G_def}
\mathcal{G}_{r,\eta}(\rho,\bm{m};f):=\mathcal{G}(\rho,\bm{m}),
\end{equation}
if $(\rho,\bm{m})\in D_M$ and $\mathcal{G}_{r,\eta}(\rho,\bm{m};f)=+\infty$ otherwise.

\begin{theorem}[Stability]\label{theo:stability}
	Assume that $f^n\to \tilde{f}$ strongly in $Y$ and that
	\begin{equation*}
	(\rho^n,\bm{m}^n)\in \argmin_{(\rho,\bm{m})\in D_M} \mathcal{G}_{r,\eta}(\rho,\bm{m};f^n).
	\end{equation*}
	Then there exists a subsequence of $\{(\rho^n,\bm{m}^n)\}$ weakly converging in $L^2(0,1;L^2(\Omega))\times L^2(0,1;L^2(\Omega)^2)$ and the limit is a minimizer of $\mathcal{G}_{r,\eta}(\cdot;\tilde{f})$.	
	
\end{theorem}
\begin{proof}
	Firstly, it follows from the definition $\mathcal{G}_{r,\eta}$ in \eqref{G_def} that
	\begin{equation*}
	\begin{aligned}
		\mathcal{G}_{r,\eta}(\rho^n,\bm{m}^n;\tilde{f})&=\int_{0}^{1} \int_{\Omega} |\bm{m}^n| \mathrm{d}x\mathrm{d}t +|\rho^n(1,\cdot)|_{\WATV} + \frac{r}{2}\|K\rho^n(1,\cdot)-\tilde{f}\|_{Y}^2 +\frac{\eta}{2}\int_{0}^{1}\|\rho^n(t,\cdot)\|^2\mathrm{d}t\\
		&\leq 2\mathcal{G}_{r,\eta}(\rho^n,\bm{m}^n;f^n)+r\|f^n-\tilde{f}\|_{Y}^2.
	\end{aligned}
	\end{equation*}
	Since $(\rho^n,\bm{m}^n)$ is a minimizer of $\mathcal{G}_{r,\eta}(\cdot;f^n)$, and by choosing $\rho$ with $\rho(t,\cdot)=\mu_0$ for all $t\in[0,1]$ and $\bm{m}=0$, we have that
	\begin{equation*}
    \begin{aligned}
	\mathcal{G}_{r,\eta}(\rho^n,\bm{m}^n;\tilde{f})&\leq2\mathcal{G}_{r,\eta}(\rho,0;f^n)+r\|f^n-\tilde{f}\|_{Y}^2\\
    &=2|\mu_0|_{\WATV}+r\|K\mu_0-f^n\|^2_Y+\eta\int_0^1\|\mu_0\|^2_{L^2}\mathrm{d}t+r\|f^n-\tilde{f}\|_{Y}^2\\
    &\leq 2|\mu_0|_{\WATV} + 2r\|K\mu_0\|_Y^2+2r\|f^n\|_Y^2+\eta\|\mu_0\|^2_{L^2}+r\|f^n-\tilde{f}\|_{Y}^2\\
    &<C_3<\infty, \quad \text{for all $n$},
    \end{aligned}
	\end{equation*}
	where $C_3>0$ is constant. The second to last inequality follows from the convergence $f^n\to \tilde{f}$ in $Y$.
	By the same deduction of Theorem \ref{theo:existence}, it follows that there exists a subsequence of $(\rho^n,\bm{m}^n)$ (not relabeled), such that
	\begin{equation*}
    \begin{aligned}
        &\rho^n \wrightarrow\tilde{\rho} \quad \text{weakly in $L^2(0,1;L^2(\Omega)) $}, \quad \rho^n(1,\cdot) \wrightarrow\tilde{\rho}(1,\cdot) \quad \text{weakly in $L^2(\Omega) $},\\
        &\bm{m}^n{\wrightarrow}\tilde{\bm{m}} \quad \text{weakly in $L^2(0,1;L^2(\Omega)^2)$}.
    \end{aligned}
	\end{equation*}
	Thus, we are left to show $(\tilde{\rho},\tilde{\bm{m}})$ is a minimizer of $\mathcal{G}_{r,\eta}(\cdot;\tilde{f})$.
	
	Since $f^n\to\tilde{f}$ in $Y$, we have $K\rho^n(1,\cdot)-f^n\wrightarrow K\tilde{\rho}(1,\cdot)-\tilde{f}$ weakly in $Y$. Also, by the weakly lower semicontinuity of the functional, we have
	\begin{equation}\label{Glsc}
	\mathcal{G}_{r,\eta}(\tilde{\rho},\tilde{\bm{m}};\tilde{f})\leq \liminf_n \mathcal{G}_{r,\eta}(\rho^n,\bm{m}^n;f^n).
	\end{equation}
	Moreover, $(\rho^n,\bm{m}^n)$ minimizing $\mathcal{G}_{r,\eta}(\cdot;f^n)$ can deduce that
	\begin{equation*}
	\mathcal{G}_{r,\eta}(\rho^n,\bm{m}^n;f^n)\leq \mathcal{G}_{r,\eta}(\rho,\bm{m};f^n), \quad \text{for all $(\rho,\bm{m})\in L^2(0,1;L^2(\Omega))\times L^2(0,1;L^2(\Omega)^2)$}.
	\end{equation*}
	This, together with \eqref{Glsc} and $\mathcal{G}_{r,\eta}(\rho,\bm{m};f^n)\to\mathcal{G}_{r,\eta}(\rho,\bm{m};\tilde{f})$, implies that
	\begin{equation*}
	\mathcal{G}_{r,\eta}(\tilde{\rho},\tilde{\bm{m}};\tilde{f})\leq\mathcal{G}_{r,\eta}(\rho,\bm{m};\tilde{f}),\quad \text{for all $(\rho,\bm{m})\in L^2(0,1;L^2(\Omega))\times L^2(0,1;L^2(\Omega)^2)$},
	\end{equation*}
	which concludes the proof.
\end{proof}
\section{Discretization and Algorithm}\label{sec:disandalg}
In this section, we start to solve our proposed model \eqref{generalmodel}. Firstly, we use finite difference to discretize the proposed model by using centered and staggered grids. The resulting discrete problem is an $\ell_1$- and $\ell_2$-type optimization problem with linear constraints, and we then consider using the primal-dual method \cite{cp} to solve it.

\subsection{Discretization}\label{sub:discre}

We discretize the continuous time domain $T=[0,1]$ into $n_t$ points, defining the discrete temporal space as
\[
    T = \left\{ t_k = k\Delta t \mid k = 0, \ldots, n_t-1 \right\},
\]
where the time step size is $\Delta t = \frac{1}{n_t - 1}$. Similarly, the spatial domain $\Omega=[0,1]^2$ is uniformly discretized into $n_x$ and $n_y$ points along the two dimensions, with step sizes $\Delta x = \frac{1}{n_x - 1}$ and $\Delta y = \frac{1}{n_y - 1}$, which corresponds to the centered spatial grid given by
\[
    \Omega_c = \left\{ (x_i, y_j) = (i\Delta x, j\Delta y) \mid i = 0, \ldots, n_x-1,\ j = 0, \ldots, n_y-1 \right\}.
\]
Following the discretization for the fluid dynamics, we introduce the staggered spatial grids defined as
\[
\begin{aligned}
    \Omega_s^x &= \left\{ (x_{i - \frac{1}{2}}, y_j) = \left((i - \tfrac{1}{2})\Delta x, j\Delta y\right) \mid i = 0, \ldots, n_x,\ j = 0, \ldots, n_y-1 \right\}, \\
    \Omega_s^y &= \left\{ (x_i, y_{j - \frac{1}{2}}) = \left(i\Delta x, (j - \tfrac{1}{2})\Delta y\right) \mid i = 0, \ldots, n_x-1,\ j = 0, \ldots, n_y \right\}.
\end{aligned}
\]
Based on these independent temporal and spatial grids, we construct the corresponding vector spaces of functions and map the variables to these discretized spaces accordingly:
\begin{itemize}
    \item \textbf{Centered Spatial Space}: Denoted by $W = \{ w: \Omega_c \rightarrow \mathbb{R} \}$. The dual variables $\psi_1$ and $\psi_2$ are defined strictly on this centered grid, meaning $\psi_1, \psi_2 \in W$. The space $W$ is endowed with the inner product $\langle w,w' \rangle_W = \sum_{i=0}^{n_x-1}\sum_{j=0}^{n_y-1}w_{i,j}w'_{i,j}$ and the induced norm $\|w\|_2 = \sqrt{\langle w,w\rangle_W}$. We also define the $\ell_1$-norm as $\|w\|_1 = \sum_{i=0}^{n_x-1}\sum_{j=0}^{n_y-1}|w_{i,j}|$. 
    \item \textbf{Centered Temporal-Spatial Space}: Defined as $U_c = \{ u: T \times \Omega_c \rightarrow \mathbb{R} \}$, where the grid points are located at $(t_k, x_i, y_j)$. The density $\rho$ and the dual variable $\phi$ are defined on this space, i.e., $\rho, \phi \in U_c$. The space $U_c$ will also be endowed with the inner product $\langle u,u' \rangle_{U_c} = \sum_{k=0}^{n_t-1}\sum_{i=0}^{n_x-1}\sum_{j=0}^{n_y-1}u_{k,i,j}u'_{k,i,j}$ and the norm $\|u\|_2 = \sqrt{\langle u,u \rangle_{U_c}}$.
    \item \textbf{Staggered Temporal-Spatial Spaces}: We define the spaces $U_s^x = \{ u: T \times \Omega_s^x \rightarrow \mathbb{R} \}$ and $U_s^y = \{ u: T \times \Omega_s^y \rightarrow \mathbb{R} \}$, with evaluation points positioned at $(t_k, x_{i - \frac{1}{2}}, y_j)$ and $(t_k, x_i, y_{j - \frac{1}{2}})$, respectively. The components of the momentum vector field $\bm{m} = ({m_1}, {m_2})$ reside on these staggered grids, where ${m_1} \in U_s^x$ and ${m_2} \in U_s^y$. Furthermore, we define the inner products as $\langle u,u' \rangle_{U_s^x} = \sum_{k=0}^{n_t-1}\sum_{i=0}^{n_x}\sum_{j=0}^{n_y-1} u_{k,i,j} u'_{k,i,j}$ and $\langle u,u' \rangle_{U_s^y} = \sum_{k=0}^{n_t-1}\sum_{i=0}^{n_x-1}\sum_{j=0}^{n_y}u_{k,i,j} u'_{k,i,j}$, along with the corresponding induced norms $\|u\|_2 = \sqrt{\langle u,u \rangle_{U_s^x}}$ for $u \in U_s^x$ and $\|u\|_2 = \sqrt{\langle u,u \rangle_{U_s^y}}$ for $u\in U_s^y$. Additionally, we define $\|\bm{m}\|^2_2 = \|m_1\|_2^2 + \|m_2\|_2^2$ for $\bm{m} \in U_s^x \times U_s^y$.
    \item \textbf{Sinogram Space}: Let $K: W \rightarrow Y$ denote the discrete Radon transform, where $Y$ represents the discrete measurement space. The dual variable $\varphi$ is defined in this space. Also, the space $Y$ is equipped with the standard inner product and the $\ell_2$ norm.
\end{itemize}

We now describe the discretization schemes adopted for the operators used throughout this paper. The discrete time derivative $\partial_t :U_c\rightarrow U_c$ of $\rho$ is approximated using central differences in the interior and one-sided differences at the boundaries:
\[
(\partial_t\rho)_{k,i,j} =
\begin{cases}
\dfrac{1}{\Delta t}(\rho_{1,i,j} - \rho_{0,i,j}), & \text{if } k = 0,\\[6pt]
\dfrac{1}{2\Delta t} (\rho_{k+1,i,j} - \rho_{k-1,i,j}), & \text{if } 0 < k < n_t - 1,\\[6pt]
\dfrac{1}{\Delta t} (\rho_{n_t - 1,i,j} - \rho_{n_t - 2,i,j}), & \text{if } k = n_t - 1.
\end{cases}
\]
The transpose of this discrete time derivative operator $\partial_t^\top :U_c\rightarrow U_c$, acting on $\phi$, is defined as
\[
(\partial_t^\top\phi)_{k,i,j} =
\begin{cases}
\dfrac{1}{\Delta t}\left(-\dfrac{\phi_{1,i,j}}{2} - \phi_{0,i,j}\right), & \text{if } k = 0,\\[6pt]
\dfrac{1}{\Delta t}\left(-\dfrac{\phi_{2,i,j}}{2} + \phi_{0,i,j}\right), & \text{if } k = 1,\\[6pt]
\dfrac{1}{2\Delta t}(-\phi_{k+1,i,j} + \phi_{k-1,i,j}), & \text{if } 1 < k < n_t - 2,\\[6pt]
\dfrac{1}{\Delta t}\left(-\phi_{n_t -1,i,j} + \dfrac{\phi_{n_t - 3,i,j}}{2}\right), & \text{if } k = n_t - 2,\\[6pt]
\dfrac{1}{\Delta t}\left(\phi_{n_t - 1,i,j} + \dfrac{\phi_{n_t-2,i,j}}{2}\right), & \text{if } k = n_t -1.
\end{cases}
\]

The discrete divergence operator $\operatorname{div}:U_s^x\times U_s^y \rightarrow U_c$ of $\bm m$ is defined as
\[
(\operatorname{div}\bm m)_{k,i,j} =
\frac{{(m_1)}_{k,i + \frac{1}{2},j} - {(m_1)}_{k,i - \frac{1}{2},j}}{\Delta x}
+ \frac{{(m_2)}_{k,i,j + \frac{1}{2}} - {(m_2)}_{k,i,j - \frac{1}{2}}}{\Delta y},
\]
for $k = 0, \ldots, n_t - 1$, $i = 0, \ldots, n_x - 1$, and $j = 0, \ldots, n_y - 1$. To enforce the zero-flux boundary condition, the staggered fields at the domain boundaries are set to zero for each $k$, such that ${(m_1)}_{k,-\frac{1}{2},j} = {(m_1)}_{k,n_x - \frac{1}{2},j} = 0$ for all $j$, and ${(m_2)}_{k,i,-\frac{1}{2}} = {(m_2)}_{k,i,n_y - \frac{1}{2}} = 0$ for all $i$.
The corresponding discrete transpose operator $\operatorname{div}^\top : U_c \rightarrow U_s^x \times U_s^y$ is defined component-wise as $\operatorname{div}^\top\phi = (\operatorname{div}_1^\top\phi, \operatorname{div}_2^\top\phi)$, with the respective components evaluated as follows:
$$
    (\operatorname{div}_1^\top\phi)_{k,i - \frac{1}{2},j} =
    \begin{cases}
        -\dfrac{1}{\Delta x}(\phi_{k,i,j} - \phi_{k,i-1,j}), & \text{if } i = 1,\ldots,n_x-1,\\[6pt] 0, & \text{if } i = 0,n_x,
    \end{cases}
$$
and
$$
(\operatorname{div}_2^\top\phi)_{k,i,j - \frac{1}{2}} =
    \begin{cases}
        -\dfrac{1}{\Delta y}(\phi_{k,i,j} - \phi_{k,i,j-1}), & \text{if } j = 1,\ldots,n_y-1,\\[6pt] 0, & \text{if } j = 0,n_y.
    \end{cases}
$$

Define the discrete spatial gradient operator $\nabla : W \rightarrow W \times W$ for $u \in W$ as $\nabla u = (\nabla_x u, \nabla_y u)$, where its components $\nabla_x : W \rightarrow W$ and $\nabla_y : W \rightarrow W$ are explicitly given by:
$$
(\nabla_x u)_{i,j} =
\begin{cases}
    \dfrac{1}{\Delta x}\big(u_{i+1,j} - u_{i,j}\big), & \text{if } 0 \leq i < n_x-1,\\[6pt] 0, & \text{if } i = n_x-1,
\end{cases}
$$
and
$$
    (\nabla_y u)_{i,j} =
    \begin{cases}
        \dfrac{1}{\Delta y}\big(u_{i,j+1} - u_{i,j}\big), & \text{if } 0 \leq j < n_y-1,\\[6pt] 0, & \text{if } j = n_y-1.
    \end{cases}
$$
For a vector field $\psi = (\psi_1, \psi_2) \in W \times W$, the corresponding spatial adjoint operator $\nabla^\top : W \times W \rightarrow W$ is defined as $\nabla^\top \psi = \nabla_x^\top \psi_1 + \nabla_y^\top \psi_2$, where the components are evaluated as:
$$
(\nabla_x^\top \psi_1)_{i,j} =
\begin{cases}
    -\dfrac{1}{\Delta x}(\psi_1)_{0,j}, & \text{if } i = 0,\\[6pt] -\dfrac{1}{\Delta x}\big((\psi_1)_{i,j} - (\psi_1)_{i-1,j}\big), & \text{if } 0<i<n_x-1,\\[6pt] \dfrac{1}{\Delta x}(\psi_1)_{n_x - 2,j}, & \text{if } i = n_x-1,
\end{cases}
$$
and
$$
(\nabla_y^\top \psi_2)_{i,j} =
\begin{cases}
    -\dfrac{1}{\Delta y}(\psi_2)_{i,0}, & \text{if } j = 0,\\[6pt] -\dfrac{1}{\Delta y}\big((\psi_2)_{i,j} - (\psi_2)_{i,j-1}\big), & \text{if } 0<j<n_y-1,\\[6pt] \dfrac{1}{\Delta y}(\psi_2)_{i,n_y - 2}, & \text{if } j = n_y-1.
\end{cases}
$$

In subsequent optimization step for $\bm{m}$, the application of a pointwise shrink operator requires both components of the vector field to be spatially collocated. Since the staggered components ${m_1} \in U_s^x$ and ${m_2} \in U_s^y$ are evaluated at different grid locations, such direct pointwise operations are infeasible. To overcome this limitation and align the dimensions of the components, we define a modified collocated variable $\bm{\tilde m} = (\tilde m_1, \tilde m_2) \in U_c \times U_c$ by projecting the staggered grid variables onto the centered grid. Specifically, we set $(\tilde m_1)_{k,i,j} = {(m_1)}_{k,i - \frac{1}{2},j}$ and $(\tilde m_2)_{k,i,j} = {(m_2)}_{k,i,j - \frac{1}{2}}$, for $k = 0, \ldots, n_t - 1$, $i = 0, \ldots, n_x - 1$, and $j = 0, \ldots, n_y - 1$. For this aligned field $\bm{\tilde m}$, the discrete $\ell_{2,1}$-norm is defined as
$$
    \|\bm{\tilde m}\|_{2,1} = \sum_{k = 0}^{n_t-1}\sum_{i = 0}^{n_x-1}\sum_{j = 0}^{n_y-1} \sqrt{(\tilde m_1)_{k,i,j}^2 + (\tilde m_2)_{k,i,j}^2},
$$
and we denote $\|\bm m\|_{2,1} = \|\bm{\tilde m}\|_{2,1}$ to approximate $\int_{0}^{1} \int_{\Omega} |\bm m(t,x)| \,\mathrm{d}x\mathrm{d}t$.

\subsection{Algorithm}\label{sub:algo}

Then the discrete form of \eqref{generalmodel} can be written as:
\begin{equation}
\begin{aligned}
\min_{\rho\in U_c, \bm m \in U_s^x\times U_s^y} &\quad
\|\bm m\|_{2,1} + \frac{r}{2}\|K\rho_{n_t-1}-f\|_2^2 + \|\alpha_1\odot\nabla_x\rho_{n_t-1}\|_1 + \|\alpha_2\odot\nabla_y\rho_{n_t-1}\|_1 + \frac{\eta}{2}\|\rho\|_2^2, \\
\text{s.t. }& \quad \partial_t \rho + \operatorname{div}\bm m = 0, \quad \rho\geq 0,
\end{aligned}
\label{eq:OT-WATV_discrete}
\end{equation}
where $\odot$ denotes the element-wise product, $\alpha_1, \alpha_2 \in W$ are the weight matrices of the WATV term,  and $\rho_k$ denotes the value of $\rho$ at time index $k$. We omit the initial condition of $\rho(0,\cdot) = \mu_0$ in $D_M$ which easily holds in iterative procedure and the bounded constraint of $\bm{m}$ is also omitted due to choosing the constant $M$ by a large numerical value.

By performing the non-negativity constraint of $\rho$ as indicator function, and applying Lagrangian duality and Fenchel duality, we can obtain following saddle-point formulation of \eqref{eq:OT-WATV_discrete}:

\begin{equation}
    \begin{aligned}
    \min_{\rho\in U_c, \bm m\in U_s^x\times U_s^y}&\quad\max_{\varphi\in Y, \psi_1\in W,\psi_2\in W, \phi\in U_c}
    \quad \bigg\{\mathcal F (\rho,\bm m; \varphi,\psi_1,\psi_2,\phi)\\
    =& \|\bm m\|_{2,1}+ r\langle\varphi, K\rho_{n_t-1}-f\rangle - \frac{r}{2}\|\varphi\|_2^2 + \langle\psi_1, \nabla_x\rho_{n_t-1}\rangle- \mathcal{I}_{\mathcal B_{\alpha_1}}(\psi_1)\\
    &+ \langle\psi_2, \nabla_y\rho_{n_t-1}\rangle - \mathcal{I}_{\mathcal B_{\alpha_2}}(\psi_2) + \frac{\eta}{2}\|\rho\|_2^2 + 
    \langle\phi, \partial_t\rho + \operatorname{div}\bm m\rangle  + \mathcal{I}_{\geq0}(\rho)\bigg\},
    \end{aligned}
    \label{eq:update_1}   
\end{equation}
where $\varphi, \psi_1, \psi_2$, and $\phi$ are the dual variables. $\mathcal{I}_{\mathcal{B}_{\alpha_k}}(\psi)$ denotes the indicator function for the set $\mathcal{B}_{\alpha_k} = \{ \psi \in W \mid |\psi_{i,j}| \leq (\alpha_k)_{i,j}, \forall i,j \}, k = 1,2$, returning $0$ if $\psi\in \mathcal{B}_{\alpha_k}$, and $+\infty$ otherwise.
$\mathcal{I}_{\geq0}(\rho)$ denotes the non-negativity indicator function.

By employing the primal--dual algorithm \cite{cp}, we derive the update formulas for both the primal and dual variables:
\[
\left\{
\begin{aligned}
	(\varphi^{l+1}, \psi_1^{l+1},  \psi_2^{l+1}, \phi^{l+1}) &= \operatorname*{argmax}\limits_{\varphi, \psi_1, \psi_2, \phi} \bigg\{ \mathcal F(\bar\rho^l, \bar{\bm m}^l ;\varphi,\psi_1,\psi_2, \phi)  \\
	-\frac{1}{2\tau}\| \varphi &- \varphi^l \|_2^2 -\frac{1}{2\tau}\| \psi_1 - \psi_1^l \|_2^2-\frac{1}{2\tau}\| \psi_2 - \psi_2^l \|_2^2 -\frac{1}{2\tau}\| \phi - \phi^l \|_2^2
	\bigg\},\\
	(\rho^{l+1},\bm m^{l+1}) &= \operatorname*{argmin}\limits_{\rho, \bm m} \bigg\{ \mathcal F(\rho, \bm m; \varphi^{l+1}, \psi_1^{l+1}, \psi_2^{l+1}, \phi^{l+1}) \\
	& + \frac{1}{2\nu}\| \rho - \rho^l \|_2^2 + \frac{1}{2\nu}\|\bm m - \bm m^l\|_2^2 \bigg\}, \\
	(\bar\rho^{l+1}, \bar {\bm m}^{l+1}) &= 2(\rho^{l+1},\bm m^{l+1}) - (\rho^l,\bm m^l),
\end{aligned}
\right.
\]
where $\tau$ and $\nu$ are the step sizes of dual and primal variables, respectively.

In the iterative steps, the updates to each variable are independent, making it easy to derive the solution to the respective subproblems. For the dual variables $ \varphi $ and $ \phi $, each term in their maximization problem is differentiable. Therefore, by applying the optimality conditions, the optimal solutions, and consequently the update formulas, can be easily obtained, which are

\begin{equation}
\begin{aligned}
\varphi^{l+1} 
&= \operatorname*{argmax}\limits_\varphi \bigg\{ r\langle \varphi, K\bar\rho^{l}_{n_t-1}-f\rangle  - \dfrac{r}{2}\|\varphi\|^2_2 - \frac{1}{2\tau}\|\varphi-\varphi^l\|_2^2 \bigg\} \\
&= \frac{1}{1+r\tau}(\varphi^l + r\tau(K\bar\rho^l_{n_t-1} - f)),
\end{aligned}
\end{equation}
and
\begin{equation}
\begin{aligned}
\phi^{l+1} 
&= \operatorname*{argmax}\limits_\phi \bigg\{ \langle \phi,\partial_t\bar\rho^l + \operatorname{div}\bar{\bm m}^l\rangle  - \frac{1}{2\tau}\|\phi - \phi^l\|_2^2 \bigg\} \\
&= \phi^l + \tau(\partial_t\bar\rho^l + \operatorname{div}\bar{\bm m}^l).
\end{aligned}
\end{equation}

For the dual variables $\psi_1$ and $\psi_2$, the related maximization problems consist of the linear term and the quadratic term, and the resulting problem can be expressed in the form of proximal operators that are related to pointwise projections on constraint sets.

\begin{equation}
\begin{aligned}
\psi_1^{l+1} 
&= \operatorname*{argmax}\limits_{\psi_1} \bigg\{ \langle \psi_1, \nabla_x\bar\rho^l_{n_t-1}\rangle  - \mathcal I_{\mathcal B_{\alpha_1}}(\psi_1) - \frac{1}{2\tau}\|\psi_1 - \psi_1^l\|_2^2 \bigg\} \\
&= \operatorname*{argmin}\limits_{\psi_1} \bigg\{ \frac{1}{2\tau}\|\psi_1 - \psi_1^l - \tau\nabla_x\bar\rho^l_{n_t-1}\|_2^2 + \mathcal I_{\mathcal B_{\alpha_1}}(\psi_1) \bigg\} \\
&= \mathrm{Proj}_{\mathcal B_{\alpha_1}}(\psi_1^l + \tau\nabla_x\bar\rho^l_{n_t-1}),
\end{aligned}
\end{equation}

\begin{equation}
\begin{aligned}
\psi_2^{l+1} 
&= \operatorname*{argmax}\limits_{\psi_2} \bigg\{ \langle \psi_2, \nabla_y\bar\rho^l_{n_t-1}\rangle  - \mathcal I_{\mathcal B_{\alpha_2}}(\psi_2) - \frac{1}{2\tau}\|\psi_2 - \psi_2^l\|_2^2 \bigg\} \\
&= \operatorname*{argmin}\limits_{\psi_2} \bigg\{ \frac{1}{2\tau}\|\psi_2 - \psi_2^l - \tau\nabla_y\bar\rho^l_{n_t-1}\|_2^2 + \mathcal I_{\mathcal B_{\alpha_2}}(\psi_2) \bigg\} \\
&= \mathrm{Proj}_{\mathcal B_{\alpha_2}}(\psi_2^l + \tau\nabla_y\bar\rho^l_{n_t-1}),
\end{aligned}
\end{equation}
where $\mathrm{Proj}_{\mathcal B_{\alpha_k}}(\cdot)$ for $k \in \{1, 2\}$ denotes the Euclidean projection operator onto the convex set $\mathcal B_{\alpha_k}$. Due to the separable nature of the pointwise constraints in $\mathcal B_{\alpha_k}$, this projection is computed pointwise. Specifically, for any input $\tilde{w} \in W$, its projection $w = \mathrm{Proj}_{\mathcal B_{\alpha_k}}(\tilde{w})$ is computed as:
\begin{equation}
w_{i,j} = \frac{\tilde{w}_{i,j}}{\max\left(1, \frac{|\tilde{w}_{i,j}|}{(\alpha_k)_{i,j}}\right)}, \quad \forall i, j.
\end{equation}

The primal variable $\rho$ is defined over all time steps. At each step, the update with respect to the dual variable $\phi$ is performed to incorporate image information conveyed by optimal transport, which reads as

\begin{equation}
\rho^{l+1}
= \operatorname*{argmin}\limits_\rho \bigg\{ 
 \langle \phi^{l+1},\partial_t\rho\rangle + \frac{\eta}{2}\|\rho\|_2^2  + \frac{1}{2\nu}\|\rho - \rho^l\|_2^2 + \mathcal{I}_{\geq0}(\rho)
\bigg\} = \mathrm{Proj}_{\geq0}\big(\frac{1}{\nu\eta + 1}(\rho^l - \nu\partial_t^\top\phi^{l+1})\big),
\end{equation}
where $\mathrm{Proj}_{\geq0}$ denotes the non-negative projection pointwisely.
Moreover, $\rho_{n_t-1}$ additionally incorporates information from the fidelity term and the WATV term.
\begin{equation}
\begin{aligned}
\rho^{l+1}_{n_t-1} 
&= \operatorname*{argmin}\limits_{\rho_{n_t-1}} \bigg\{ 
r\langle \varphi^{l+1}, K\rho_{n_t-1}\rangle  + \langle \psi_1^{l+1}, \nabla_x\rho_{n_t-1}\rangle  + \langle \psi_2^{l+1}, \nabla_y\rho_{n_t-1}\rangle + \langle \phi^{l+1}_{n_t-1},(\partial_t\rho)_{n_t-1}\rangle \\
& \qquad \qquad \qquad + \frac{\eta}{2}\|\rho_{n_t-1}\|_2^2 + \frac{1}{2\nu}\|\rho_{n_t-1} - \rho^l_{n_t-1}\|_2^2 + \mathcal{I}_{\geq0}(\rho_{n_t-1})
\bigg\} \\
&= \operatorname*{argmin}\limits_{\rho_{n_t-1}} \bigg\{ 
\langle \rho_{n_t-1}, rK^\top\varphi^{l+1} + \nabla_x^\top\psi_1^{l+1} + \nabla_y^\top \psi_2^{l+1} +  (\partial_t^\top\phi^{l+1})_{n_t-1}\rangle \\ &\qquad \qquad \qquad + \frac{\eta}{2}\|\rho_{n_t-1}\|_2^2 + \frac{1}{2\nu}\|\rho_{n_t-1} - \rho^l_{n_t-1}\|_2^2 + \mathcal{I}_{\geq0}(\rho_{n_t-1})
\bigg\} \\
&= \mathrm{Proj}_{\geq0}\big(\frac{1}{\nu\eta + 1}( \rho^l_{n_t-1} - \nu(r K^\top\varphi^{l+1} + \nabla_x^\top\psi_1^{l+1} + \nabla_y^\top\psi_2^{l+1} + (\partial_t^\top\phi^{l+1})_{n_t-1}))\big).
\end{aligned}
\end{equation}

For the primal variable $\bm m$, it can be rewritten as a subproblem in the form of a proximal operator, given by

\begin{equation}
\begin{aligned}
\bm m^{l+1} 
&= \operatorname*{argmin}_{\bm m} \bigg\{ \|\bm m\|_{2,1} + \langle\operatorname{div}^\top\phi^{l+1},\bm m\rangle + \frac{1}{2\nu}\|\bm m - \bm m^l\|_2^2 \bigg\} .
\end{aligned}
\end{equation}
By the definition in Section \ref{sub:discre}, we first compute $\tilde{\bm{m}}$ and then extend it by zero boundary condition at the end of staggered grids to recover $\bm{m}$.
By setting $\overline{\divv^\top\phi^{l+1}}=(\overline{\divv_1^\top\phi^{l+1}},\overline{\divv_2^\top\phi^{l+1}})\in U_c\times U_c$ such that $(\overline{\divv_1^\top\phi^{l+1}})_{k,i,j}=(\divv_1^\top\phi^{l+1})_{k,i-\frac{1}{2},j}$, $(\overline{\divv_2^\top\phi^{l+1}})_{k,i,j}=(\divv_2^\top\phi^{l+1})_{k,i,j-\frac{1}{2}}$ for $k = 0, \ldots, n_t - 1$, $i = 0, \ldots, n_x - 1$, and $j = 0, \ldots, n_y - 1$, then the $\bm m$-subproblem can be reformulated as 
\begin{equation}
\begin{aligned}
\tilde{\bm m}^{l+1}
&= \operatorname*{argmin}_{\tilde{\bm m}} \bigg\{ \|\tilde{\bm m}\|_{2,1} + \langle\overline{\divv^\top\phi^{l+1}},\tilde{\bm m}\rangle + \frac{1}{2\nu}\|\tilde{\bm m} - \tilde{\bm m}^l\|_2^2 \bigg\} \\
&= \operatorname*{argmin}_{\tilde{\bm m}} \bigg\{ \|\tilde{\bm m}\|_{2,1} + \frac{1}{2\nu}\|\tilde{\bm m} - \tilde{\bm m}^l + \nu\overline{\divv^\top\phi^{l+1}}\|_2^2 \bigg\} \\
&= \mathrm{Shrink}_2\left({\tilde{\bm m}}^l - \nu\overline{\divv^\top\phi^{l+1}},\nu\right).
\end{aligned}
\end{equation}
Here, $\mathrm{Shrink}_2(\cdot,\nu)$ denotes the soft-thresholding operator, which acts pointwise on $\bm u \in U_c\times U_c$ as follows:
\[
\bigg(\mathrm{Shrink}_2(\bm u, \nu)\bigg)_{k,i,j} = \max\left(1 - \frac{\nu}{|\bm u_{k,i,j}|}, 0\right) \bm u_{k,i,j}, \quad \forall k,i, j,
\]
where $|\bm u_{k,i,j}| = \sqrt{({u_1}_{k,i,j})^2 + ({u_2}_{k,i,j})^2}$ represents the $\ell_2$-norm of the vector $\bm u$ at the grid point $(k,i,j)$. By convention, if $|\bm u_{k,i,j}| = 0$, the operator maps the vector to $\bm{0}$.

Combining all the update formulas, we present the update scheme in Algorithm \ref{algo:WATV}. 
\begin{algorithm}
	\caption{Primal-dual method for solving the OT-WATV model (\ref{eq:OT-WATV_discrete})}
	\noindent\textbf{Initialization:} Choose $\tau,\nu > 0$ and $\rho^0,\bm m^0,\varphi^0,\psi_1^0,\psi_2^0,\phi^0$, set $\bar\rho^0 = \rho^0,\bar{\bm m}^0 = \bm m^0$;

	\vspace{0.4em}
	\noindent\textbf{Iterations:} For $l = 0, 1, 2, \ldots$, update
	\begin{enumerate}
		\item $\varphi^{l+1} = \frac{1}{1+r\tau}(\varphi^l + r\tau(K\bar\rho^l_{n_t-1} - f))$;
		\item $\phi^{l+1} = \phi^l + \tau(\partial_t\bar\rho^l + \operatorname{div}\bar{\bm m}^l)$;
		\item $\psi_1^{l+1} = \mathrm{Proj}_{\mathcal B_{\alpha_1}}(\psi_1^l + \tau\nabla_x\bar\rho^l_{n_t-1})$;
		\item $\psi_2^{l+1} = \mathrm{Proj}_{\mathcal B_{\alpha_2}}(\psi_2^l + \tau\nabla_y\bar\rho^l_{n_t-1})$;
        \item $  \rho^{l+1}_k = \begin{cases} 
        \mathrm{Proj}_{\geq0}\big(\frac{1}{\nu\eta + 1}\left(\rho^l_k - \nu (\partial_t^\top\phi^{l+1})_k\right)\big), & 0 \leq k < n_t-1, \\[6pt] 
        \mathrm{Proj}_{\geq0}\big(\frac{1}{\nu \eta + 1}\left (\rho^l_{n_t-1} - \nu(r K^\top\varphi^{l+1} + \nabla_x^\top\psi_1^{l+1} + \nabla_y^\top\psi_2^{l+1} + (\partial_t^\top\phi^{l+1})_{n_t-1})\right )\big), & k = n_t-1;
        \end{cases}$
		\item $\tilde{ {\bm m}}^{l+1} = \mathrm{Shrink}_2({\tilde{\bm m}}^l - \nu\overline{\divv^\top\phi^{l+1}},\nu)$ and construct ${\bm m}^{l+1}$ by boundary extension;
		\item $(\bar\rho^{l+1}, \bar{\bm m}^{l+1}) = 2(\rho^{l+1},\bm m^{l+1}) - (\rho^l,\bm m^l)$;
	\end{enumerate}
	\noindent\textbf{Until the stopping criterion is satisfied;} \\
	\textbf{Return:} $(\rho^{l+1}, \bm m^{l+1})$.
    \label{algo:WATV}
\end{algorithm}

Next, based on problem (\ref{eq:OT-WATV_discrete}), we introduce an adaptive weighting strategy into the WATV regularization term. Specifically, an initial reconstruction is first obtained by using Algorithm \ref{algo:WATV}. The weights for the WATV term are then computed based on the gradient of this preliminary result, following the principle that regions with larger image gradients are assigned smaller weights. This approach reduces smoothing near edges, thereby better preserving image structures. The updated weights are incorporated into the model for a new round of reconstruction, and the resulting output is used to recompute the weights. This process is repeated iteratively. Such an adaptive weighting strategy enhances edge preservation and improves reconstruction quality. The entire updating scheme is presented in Algorithm \ref{algo:rewTV}, and the function $G(x)$ with respect to the image gradient is given below. For the initialization, we start from $(\alpha_1)_{i,j} = (\alpha_2)_{i,j} = c$, where $c$ is a constant, which is equivalent to replacing the $|\rho(1,\cdot)|_\mathrm{WATV}$ with $c|\rho(1,\cdot)|_\mathrm{ATV}$. Thus, if we perform only the first step of Algorithm \ref{algo:rewTV} once in this framework, we obtain a CT reconstruction model that incorporates optimal transport subject to an ATV constraint. We refer to this model as the OT-ATV model, while the model obtained by fully executing all steps of Algorithm \ref{algo:rewTV} is termed the OT-WATV model.

\begin{algorithm}
\caption{The reweighted method for solving the proposed OT-WATV model (\ref{eq:OT-WATV_discrete}).}
\noindent\textbf{Initialization:} Choose initial $(\alpha_1^0)_{i,j} = (\alpha_2^0)_{i,j} = c$, for $i = 0, \ldots, n_x-1,\ j = 0, \ldots, n_y-1$;

\vspace{0.4em}
\noindent\textbf{Iterations:} For $n = 0, 1, 2, \ldots$, update
\begin{enumerate}
	\item Determine $(\rho^{n+1}, \bm{m}^{n+1})$ using Algorithm \ref{algo:WATV} with fixed weights $\alpha_1^n, \alpha_2^n$;
	\item $(\alpha_1^{n+1})_{i,j} = G(|(\nabla_x\rho^{n+1}_{n_t-1})_{i,j}|)$, $\forall i,j$;
	\item $(\alpha_2^{n+1})_{i,j} = G(|(\nabla_y\rho^{n+1}_{n_t-1})_{i,j}|)$, $\forall i,j$;
\end{enumerate}

\noindent\textbf{Until the stopping criterion is satisfied;} \\
\textbf{Return:} $(\rho^{n+1}, \bm{m}^{n+1})$.
\label{algo:rewTV}
\end{algorithm}


Then the remaining problem is the choice of the weighting function $G$. Inspired by the iteratively reweighted method \cite{ochs2015iteratively}, the weight function in Algorithm \ref{algo:rewTV} can be chosen as the derivative of concave potential function. In this paper, we give three options which are
\begin{equation}\label{weightfun1}
    G_1(|u|) = 
    \begin{cases}
        \lambda - \dfrac{|u|}{\gamma}, & |u| < \lambda \gamma, \\
        0, & |u| \geq \lambda\gamma;
    \end{cases}
\end{equation}

\begin{equation}\label{weightfun2}
    G_2(|u|) = 
    \begin{cases}
        \dfrac{1}{\lambda + |u|},  & |u| < \lambda\gamma, \\
        0,                        & |u| \geq \lambda\gamma;
    \end{cases}
\end{equation}
and
\begin{equation}\label{weightfun3}
    G_3(|u|) = \dfrac{\lambda}{(1 + \lambda |u|)^2};
\end{equation}
respectively, where $\lambda,\gamma>0$ are parameter constants. The primitive function of these three weight functions correspond to the minimax concave penalty (MCP) function \cite{zhang2010nearly}, the logarithmic function \cite{nikolova2008efficient} with translation and truncation, and the rational function \cite{geman1992constrained}, respectively. Of course, there are numerous other strategies for designing weight functions, and the classical approach is to use a function that decreases with the gradient norm. In addition, the connection between the choice of the weight function and the specific concave regularizer can be referred to \cite{nikolova2005analysis,ochs2015iteratively}. Finally, we conduct our numerical experiments on the three options above, and Algorithm \ref{algo:rewTV}, equipped with these three weight-updating functions, is denoted as the OT-WATV$_1$, OT-WATV$_2$, and OT-WATV$_3$ models, respectively. 
\section{Numerical experiments}

Here, we present the numerical experiments of sparse-view CT reconstruction from incomplete projection data. In all experiments, the CPU implementation of the ASTRA toolbox \cite{van2016fast,van2015astra} was employed to construct the discrete Radon transform and obtain projection data. Specifically, the pixels of each image form a two-dimensional grid, and the projection angles in $[0,\pi)$ are evenly divided into a fixed number. For each angle, parallel rays are emitted along that direction, with the number of rays equal to the root of the
sum of squares of the pixels in the two dimensions, thereby yielding discrete projection vectors. All computations were performed on a PC equipped with an Intel Core i5-12400F CPU (2.50 GHz) and 32 GB of DDR4 RAM (3200 MHz), running Windows 11 Pro (version 25H2). The numerical experiments of the proposed models were implemented in MATLAB R2023b.

\begin{figure}[htbp]
	\centering
	\begin{tabular}{ccccc}
		
		\begin{minipage}{0.01\textwidth}
			\begin{turn}{90} target \end{turn}
		\end{minipage} &
		\begin{minipage}{0.21\textwidth}
			\includegraphics[width=\textwidth]{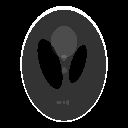}
		\end{minipage} &
		\begin{minipage}{0.21\textwidth}
			\includegraphics[width=\textwidth]{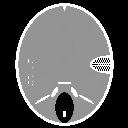}
		\end{minipage} &
		\begin{minipage}{0.21\textwidth}
			\includegraphics[width=\textwidth]{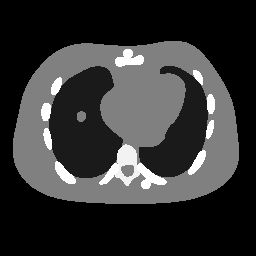}
		\end{minipage} &
		\begin{minipage}{0.21\textwidth}
			\includegraphics[width=\textwidth]{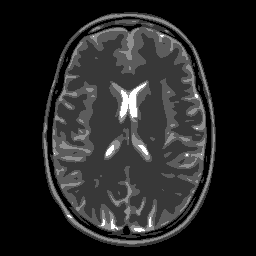}
		\end{minipage} \\[50pt]

		\begin{minipage}{0.01\textwidth}
			\begin{turn}{90} template \end{turn}
		\end{minipage} &
		\begin{minipage}{0.21\textwidth}
			\includegraphics[width=\textwidth]{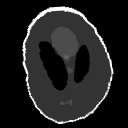}
		\end{minipage} &
		\begin{minipage}{0.21\textwidth}
			\includegraphics[width=\textwidth]{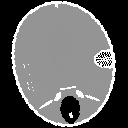}
		\end{minipage} &
		\begin{minipage}{0.21\textwidth}
			\includegraphics[width=\textwidth]{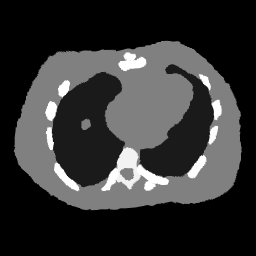}
		\end{minipage} &
		\begin{minipage}{0.21\textwidth}
			\includegraphics[width=\textwidth]{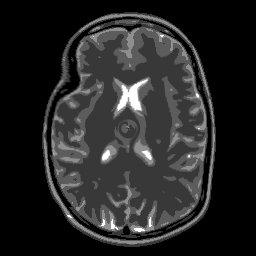}
		\end{minipage} \\[50pt]
		
		
		& \textit{shepp} & \textit{forbild} & \textit{NCAT} & \textit{brain}
		
	\end{tabular}
	\caption{Target and template images used for testing.}
	\label{fig:Templates}
\end{figure}

The target images used in our experiments are shown in Figure \ref{fig:Templates}, and the corresponding templates—obtained by deforming the original images-are displayed directly below them. We first generate some deformation fields and then apply them to the ground truth to obtain the templates. The selected test images include \textit{shepp} \cite{shepp1974fourier}, \textit{forbild} \cite{yu2012simulation}, \textit{NCAT} \cite{segars2008realistic}, and \textit{brain} \cite{guerquin2011realistic}. The resolutions of \textit{shepp} and \textit{forbild} are \(128 \times 128\), while those of \textit{NCAT} and \textit{brain} are \(256 \times 256\). Each template has the same resolution as its corresponding target image. We set the algorithm parameters of the OT-ATV and OT-WATV models to $\tau = 10^{-6}, \nu = 10$ when the size of the target image is \(128 \times 128\) and $\tau = 10^{-6}, \nu = 2$ when the size of the target image is \(256 \times 256\). Regarding time discretization, the number of time steps is set to $n_t = 8$ for both models. 
Furthermore, we set the model parameter $\eta=10^{-6}$ in our proposed model \eqref{generalmodel} for all numerical experiments.

For Algorithm 2 in this paper, we adopt the following convergence criterion to execute Algorithm 1 (i.e., Step 1 in Algorithm 2), which has been shown to be effective in practice:
$$
\frac{\|\hat\rho^{l+1} - \hat\rho^l\|}{\|f\|}\leq\epsilon
$$
where $\hat\rho^l = \frac{1}{l+1}\sum_{k=0}^l\rho^k_{n_t-1}$ and $\epsilon$ represents a specified tolerance. We choose $\epsilon = 10^{-7}$ and the maximum number of iterations is set to 3000. Additionally, the number of outer loop is fixed to 10 for OT-WATV models. 

\subsection{Preliminary experiments}

\begin{figure}[!htbp]
	\centering
	\begin{subfigure}[b]{0.19\textwidth}
		\includegraphics[width=\textwidth]{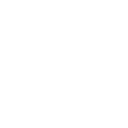}
		\caption{}
	\end{subfigure}
	\begin{subfigure}[b]{0.19\textwidth}
		\includegraphics[width=\textwidth]{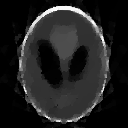}
		\caption{$\TV$}
	\end{subfigure}
	\begin{subfigure}[b]{0.19\textwidth}
		\includegraphics[width=\textwidth]{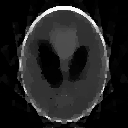}
		\caption{$\ATV$}
	\end{subfigure}
	\begin{subfigure}[b]{0.19\textwidth}
		\includegraphics[width=\textwidth]{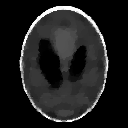}
		\caption{$\TV^+$}
	\end{subfigure}
	\begin{subfigure}[b]{0.19\textwidth}
		\includegraphics[width=\textwidth]{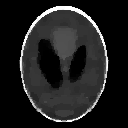}
		\caption{$\ATV^+$}
	\end{subfigure}
	
	\begin{subfigure}[b]{0.19\textwidth}
		\includegraphics[width=\textwidth]{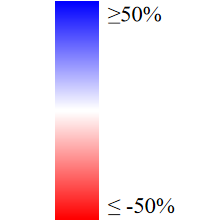}
		\caption{}
	\end{subfigure}
	\begin{subfigure}[b]{0.19\textwidth}
		\includegraphics[width=\textwidth]{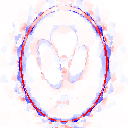}
		\caption{$\TV$ error}
	\end{subfigure}
	\begin{subfigure}[b]{0.19\textwidth}
		\includegraphics[width=\textwidth]{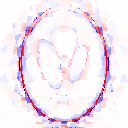}
		\caption{$\ATV$ error}
	\end{subfigure}
	\begin{subfigure}[b]{0.19\textwidth}
		\includegraphics[width=\textwidth]{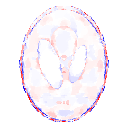}
		\caption{$\TV^+$ error}
	\end{subfigure}
	\begin{subfigure}[b]{0.19\textwidth}
		\includegraphics[width=\textwidth]{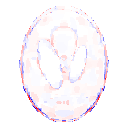}
		\caption{$\ATV^+$ error}
	\end{subfigure}
	
	\begin{subfigure}[b]{0.19\textwidth}
		\includegraphics[width=\textwidth]{figures/occupy.png}
		\caption{}
	\end{subfigure}
	\begin{subfigure}[b]{0.19\textwidth}
		\includegraphics[width=\textwidth]{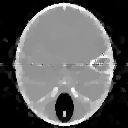}
		\caption{$\TV$}
	\end{subfigure}
	\begin{subfigure}[b]{0.19\textwidth}
		\includegraphics[width=\textwidth]{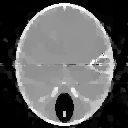}
		\caption{$\ATV$}
	\end{subfigure}
	\begin{subfigure}[b]{0.19\textwidth}
		\includegraphics[width=\textwidth]{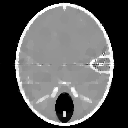}
		\caption{$\TV^+$}
	\end{subfigure}
	\begin{subfigure}[b]{0.19\textwidth}
		\includegraphics[width=\textwidth]{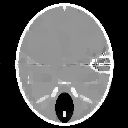}
		\caption{$\ATV^+$}
	\end{subfigure}
	
	\begin{subfigure}[b]{0.19\textwidth}
		\includegraphics[width=\textwidth]{figures/colorbar2.png}
		\caption{}
	\end{subfigure}
	\begin{subfigure}[b]{0.19\textwidth}
		\includegraphics[width=\textwidth]{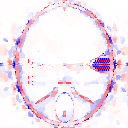}
		\caption{$\TV$ error}
	\end{subfigure}
	\begin{subfigure}[b]{0.19\textwidth}
		\includegraphics[width=\textwidth]{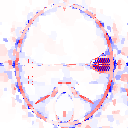}
		\caption{$\ATV$ error}
	\end{subfigure}
	\begin{subfigure}[b]{0.19\textwidth}
		\includegraphics[width=\textwidth]{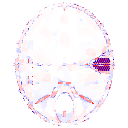}
		\caption{$\TV^+$ error}
	\end{subfigure}
	\begin{subfigure}[b]{0.19\textwidth}
		\includegraphics[width=\textwidth]{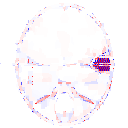}
		\caption{$\ATV^+$ error}
	\end{subfigure}
	
	\caption{The reconstructions of $\TV$, $\ATV$, $\TV^+$ and $\ATV^+$ on \textit{shepp} and \textit{forbild} when the number of projection angles is 9 and 10. The even rows exhibits the differences to the ground truth (blue indicates over and red under estimation).}
	\label{fig:shepp_compare}
\end{figure}

To examine the performance of $L^1$-Wasserstein distance and the weighted ATV in the proposed model, we show some preliminary experiments in this subsection. We first consider isotropic total variation and anisotropic total variation  regularization models, which correspond to $\min_u \alpha\mathcal{R}(u)+\frac{1}{2}\|Ku-f\|^2$ by setting $\mathcal R(u) = |u|_{\mathrm{TV}}$ and $\mathcal R(u) = |u|_{\mathrm{ATV}}$. We denote the two models with a non-negative constraint as ${\TV}^+$ and ${\ATV}^+$ model. Table \ref{tab:TV_compare} presents a comparison between the TV, ATV, ${\TV}^+$ and ${\ATV}^+$ models. The corresponding reconstruction images are shown in Figure \ref{fig:shepp_compare}. Under the conditions of sparse sampling angles and the absence of non-negativity constraints, the results of $\TV$ and $\ATV$ are similar. For piecewise-constant images such as \textit{shepp} and \textit{forbild}, the $\ATV^+$ model yields slightly better results than the $\TV^+$ model.

\begin{table}[h!]
	\centering
	\caption{PSNR and SSIM values of TV, ATV, $\TV^+$ and $\mathrm{ATV}^+$ models. The target images are \textit{shepp} (9 angles, $\alpha= 0.002$) and \textit{forbild} (10 angles, $\alpha= 0.01$).}
	\begin{tabular}{ccccccc}
		\toprule
		picture & angles & & TV & ATV & $\TV^+$ & $\ATV^+$ \\
		\midrule
		\multirow{2}{*}{\textit{shepp}} & \multirow{2}{*}{9} & PSNR & 19.86 & 19.95 & 24.18 & \textbf{26.62} \\
		& & SSIM & 0.6662 & 0.6376 & 0.8923 & \textbf{0.9216} \\
		\midrule
		\multirow{2}{*}{\textit{forbild}} & \multirow{2}{*}{10} & PSNR & 19.79 & 20.00 & 23.43 & \textbf{24.09} \\
		& & SSIM & 0.6740 & 0.6549 & 0.9113 & \textbf{0.9264} \\
		\bottomrule
	\end{tabular}
	
	\vspace{3pt}
	{\footnotesize \textit{Note:} Bold values indicate the highest scores in each row.}
	\label{tab:TV_compare}
\end{table}

The next experiment is to incorporate the optimal transport term, i.e., the Wasserstein distance, as a regularizer into the $\ATV^+$ model, which is noted as the OT-ATV model in Section \ref{sec:disandalg}. It is noteworthy that, when handling the OT term, there is a natural requirement that the transported intensity values be non-negative. In this paper, we adopt the $L^1$-Wasserstein distance; see (\ref{generalmodel}). If the $L^1$-Wasserstein distance is replaced by the $L^2$-Wasserstein distance, the first term of the objective in (\ref{generalmodel}) becomes
\[
\int_0^1 \int_\Omega \frac{\|\bm{m}\|^2}{2 \rho} \;\mathrm{d}x\mathrm{d}t,
\]
while the other terms remain unchanged. In this case, the variables $\rho$ and $\bm{m}$ are coupled, which requires solving a cubic equation to obtain their values, as discussed in \cite{gao2023template}. This coupling leads to an increase in computational cost. Table \ref{tab:wasserstain_compare} shows these results obtained using the two OT terms for \textit{shepp} and \textit{forbild} images. The results indicate that the $L^1$-Wasserstein distance not only achieves a higher reconstruction quality than the $L^2$-Wasserstein distance, but is also more than four times faster to compute. These findings demonstrate that the $L^1$-Wasserstein distance is a more appropriate choice for image transport, offering superior performance in both reconstruction accuracy and computational efficiency.

\begin{table}[!htbp]
	\centering
	\caption{Performance and running time of the OT-ATV model with different OT terms. The target images are \textit{shepp} (9 angles) and \textit{forbild} (10 angles), both with 3000 iterations. The model parameters of \textit{shepp} are chosen as follows: $L^1$-Wasserstein: $r = 10$, $c = 0.001$; $L^2$-Wasserstein: $r = 10$, $c = 0.002$. The model parameters of \textit{forbild} are chosen as follows: $L^1$-Wasserstein: $r = 10$, $c = 0.002$; $L^2$-Wasserstein: $r = 10$, $c = 0.005$.}
	\label{tab:wasserstain_compare}
	\begin{tabular}{ccccc}
		\toprule
		picture & angles & & $L^1$-Wasserstein & $L^2$-Wasserstein \\
		\midrule
		\multirow{3}{*}{\textit{shepp}} & \multirow{3}{*}{9} & PSNR & \textbf{30.37} & 26.15 \\
		& & SSIM & \textbf{0.9570} & 0.9223 \\
		& & Running time & \textbf{30.94 s} & 123.04 s \\
		\midrule
		\multirow{3}{*}{\textit{forbild}} & \multirow{3}{*}{10} & PSNR & \textbf{24.53} & 24.06 \\
		& & SSIM & \textbf{0.9351} & 0.9192 \\
		& & Running time & \textbf{30.53} & 122.13 s \\
		\bottomrule
	\end{tabular}
\end{table}

\subsection{Parameter sensitivity}
This subsection investigates the sensitivity of the parameters within the proposed OT-WATV$_i$ models. The image \textit{shepp} under a 9-angle projection is employed in these experiments. Throughout the following tests, the model parameter $r$ in (\ref{generalmodel}) is set to 10 for simplicity.

\begin{figure}[!htbp]
	\centering
	\includegraphics[width=1\textwidth]{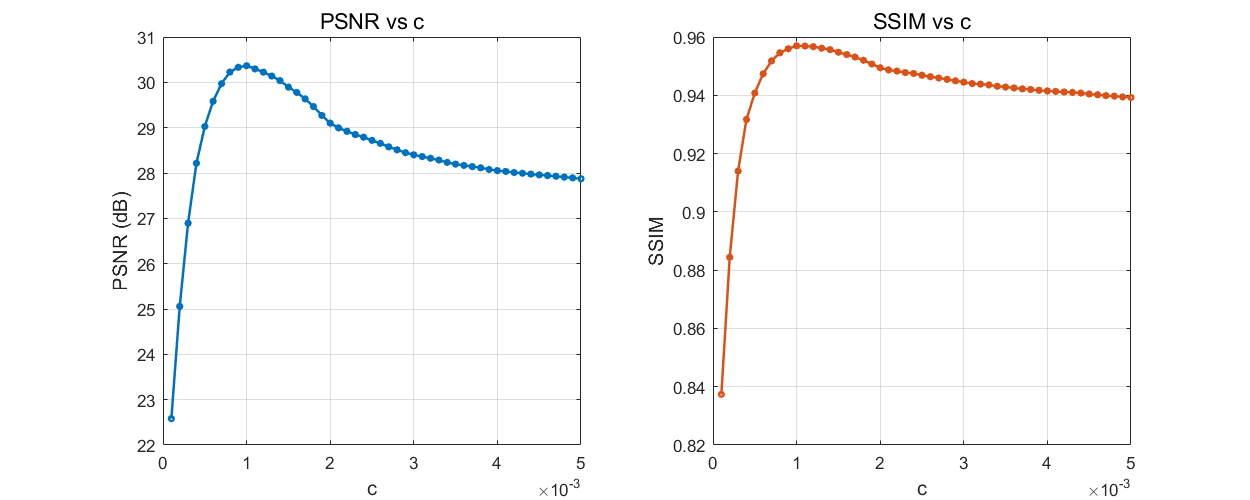}
	\caption{PSNR and SSIM values versus the initial weight parameter $c$ of the OT-ATV model.}
	\label{fig:para_ATV}
\end{figure}

First, we discuss the influence of the initial weights $\alpha_1$ and $\alpha_2$ of the WATV term in OT-WATV models. Note that weight updates in subsequent iterations are highly dependent on the previous reconstructions. Therefore, the evaluation focuses on the result of the first step of Algorithm \ref{algo:rewTV}, which is equivalent to the OT-ATV model (by denoting the initial weight $(\alpha_1)_{i,j}=(\alpha_2)_{i,j}=c$). Figure \ref{fig:para_ATV} displays the line graphs of PSNR and SSIM values versus the initial parameter $c$. In OT-ATV, parameter $c$ controls the sparsity of the boundaries. Choosing an appropriate value for 
$c$ helps preserve image edges: values that are too small introduce ghost artifacts, whereas values that are too large destroy edge structures. In this experiment, both PSNR and SSIM reach maximum when $c = 1\times10^{-3}$.

\begin{figure}[!htbp]
	\centering
	\includegraphics[width=1\textwidth]{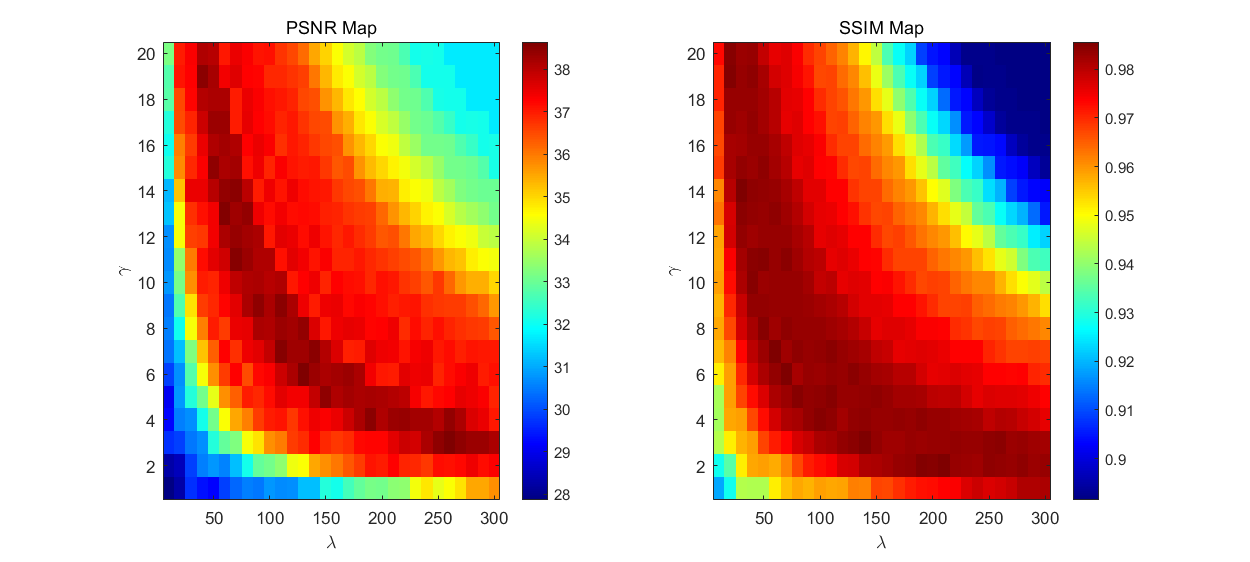}
	\caption{Sensitivity analysis of PSNR and SSIM with respect to parameters $\lambda$ and $\gamma$ for the OT-WATV$_1$ model.}
	\label{fig:para_WATV1}
\end{figure}

Next, we discuss the impact of parameter values for the three different weight functions on the OT-WATV models.
For the OT-WATV$_1$ model based on the first weight function (\ref{weightfun1}), the relationship between PSNR/SSIM and parameters $\lambda$ and $\gamma$ is shown in Figure \ref{fig:para_WATV1}. It can be observed that the parameter distribution yielding the optimal reconstruction results roughly follows an inverse proportional function, corresponding to cases where the product $\lambda \gamma$ lies within a small interval. In (\ref{weightfun1}), $\lambda \gamma$ constitutes the truncation position of the piecewise function; function values exceeding this threshold are strictly truncated to $0$. Experimental results indicate that this truncation position largely determines the final reconstruction quality. Furthermore, the trend variations of these two maps are highly synchronized, which greatly simplifies parameter tuning. 

\begin{figure}[!htbp]
	\centering
	\includegraphics[width=1\textwidth]{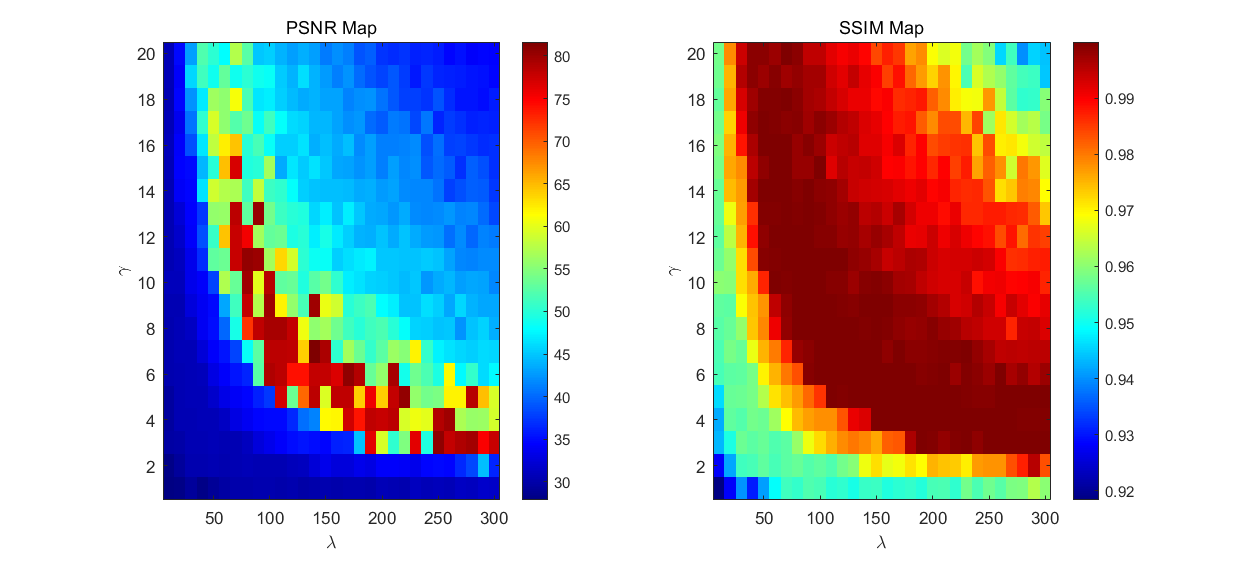}
	\caption{Sensitivity analysis of PSNR and SSIM with respect to parameters $\lambda$ and $\gamma$ for the OT-WATV$_2$ model.}
	\label{fig:para_WATV2}
\end{figure}

For the OT-WATV$_2$ model based on the second weight function (\ref{weightfun2}), the relationship between PSNR/SSIM and parameters $\lambda$ and $\gamma$ is shown in Figure \ref{fig:para_WATV2}. This weight function also introduces a truncation strategy, and the results exhibit a pattern similar to OT-WATV$_1$. The magnitude of $\lambda \gamma$ plays a critical role in the governance of weight updating, thereby determining the accuracy of the final reconstruction. In addition, SSIM is less sensitive to parameter changes than PSNR in this model, as evidenced by the larger high-value regions. 

\begin{figure}[!htbp]
	\centering
	\includegraphics[width=1\textwidth]{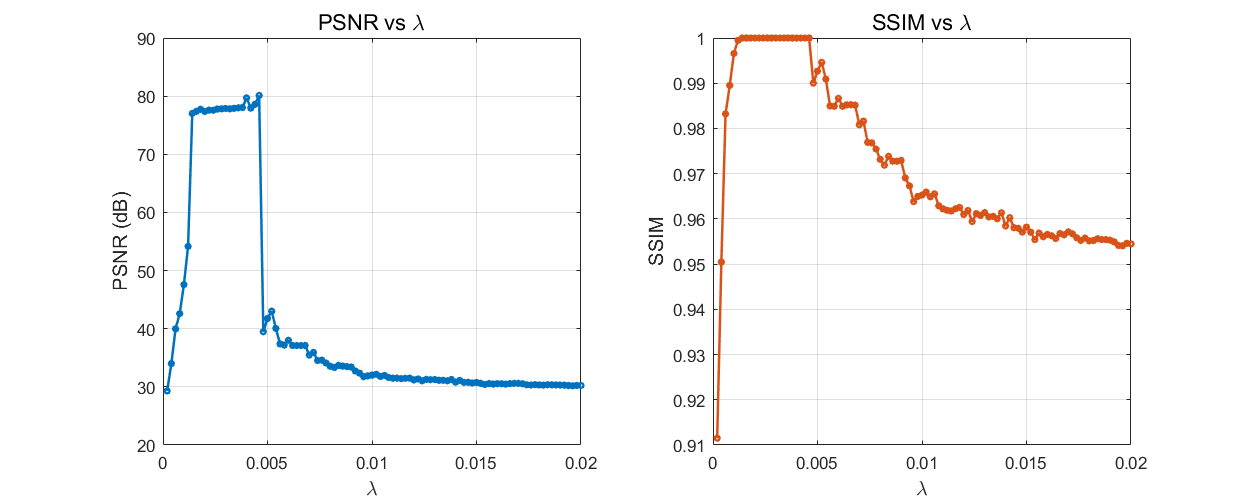}
	\caption{Evolution of PSNR and SSIM with respect to the parameter $\lambda$ in the OT-WATV$_3$ model.}
	\label{fig:para_WATV3}
\end{figure}

For the OT-WATV$_3$ model employing the third weight function (\ref{weightfun3}), the trends of PSNR and SSIM with respect to parameter $\lambda$ are shown in Figure \ref{fig:para_WATV3}. Unlike the previous two cases, this weight function does not perform a hard truncation on the input gradient information. Instead, it still penalizes high-gradient regions even though it decreases monotonically. In general, one parameter is easy to tune in experiments. We observe that it performs well and is stable only within a narrow range; once outside this interval, the results degrade sharply. Fortunately, our experiments reveal that the effective range of $\lambda$ is consistent, and an exhaustive search between 0.001 and 0.01 is sufficient in most images.

\subsection{Noise-free case}
In this subsection, we present the experimental results for the noise-free case. For comparison, we include LDDMM and TBIR, as described in related works. The algorithmic parameters are kept the same as in the original works, whereas the model parameters are tuned to obtain better results. The following seven models are presented and compared below: $\ATV^+$, LDDMM, TBIR, OT-ATV, OT-WATV$_1$, OT-WATV$_2$, and OT-WATV$_3$. Note that the OT-ATV corresponds to the model whose weighted function is chosen as a constant and the OT\text{-}WATV$_i$ is the weighted form defined in Section \ref{sec:disandalg}. Additionally, we exhibit reconstructed images along with their corresponding error maps to facilitate a clear comparison of reconstruction quality, and evaluate CT reconstruction performance using PSNR and SSIM. Overall, the proposed model achieves superior reconstruction performance with edge-preserving. The LDDMM and TBIR models exhibit high stability even with a small number of projection angles due to its diffeomorphic property, but they fail to meet the requirements for accurate edge reconstruction.

\begin{table}[!htbp]
	\centering
	\caption{The reconstruction results of $\text{ATV}^+$, LDDMM, TBIR, OT-ATV, OT-WATV$_1$, OT-WATV$_2$ and OT-WATV$_3$ on images \textit{shepp}, \textit{forbild}, \textit{NCAT} and \textit{brain} with different projection angles.}
	\resizebox{\linewidth}{!}{
		\begin{tabular}{c c c c c c c c c c}
			\toprule
			picture & angles & & \multicolumn{1}{c}{$\text{ATV}^+$} & LDDMM & TBIR & OT-ATV & OT-WATV$_1$ & OT-WATV$_2$ & OT-WATV$_3$ \\
			\midrule
			\multirow{4}{*}{\textit{shepp}} 
			& \multirow{2}{*}{6} 
			& PSNR      & 17.78  & 18.70  & \textbf{23.78} & 20.41  & 20.34  & 20.33  & 20.38 \\
			&  & SSIM   & 0.6822 & 0.8219 & \textbf{0.9498} & 0.8118 & 0.8104 & 0.8097 & 0.8096 \\
			\cmidrule(lr){2-10}
			& \multirow{2}{*}{9} 
			& PSNR      & 26.62  & 19.21  & 24.59 & 30.37  & 37.33  & \textbf{79.23}  & 77.37 \\
			&  & SSIM   & 0.9246 & 0.8326 & 0.9596 & 0.9570 & 0.9845 & \textbf{1.0000} & \textbf{1.0000} \\
			\midrule
			\multirow{2}{*}{\textit{forbild}} 
			& \multirow{2}{*}{10} 
			& PSNR      & 24.09  & 18.28  & 21.46 & 24.53  & 25.10  & 25.69  & \textbf{25.74} \\
			&  & SSIM   & 0.9264 & 0.7866 & 0.9218 & 0.9351 & 0.9668 & \textbf{0.9839} & 0.9831 \\
			\midrule
			\multirow{2}{*}{\textit{NCAT}} 
			& \multirow{2}{*}{8} 
			& PSNR      & 26.23  & 24.70  & 29.73 & 27.02  & 30.30  & \textbf{30.38}  & 26.89 \\
			&  & SSIM   & 0.9204 & 0.8975 & 0.9723 & 0.9314 & 0.9739 & \textbf{0.9744} & 0.9276 \\
			\midrule
			\multirow{2}{*}{\textit{brain}} 
			& \multirow{2}{*}{36} 
			& PSNR      & 31.09  & 28.92  & 34.57 & 35.76  & 39.87  & 83.29           & \textbf{84.96} \\
			&  & SSIM      & 0.9469  & 0.9252  & 0.9777 & 0.9786  & 0.9921  & \textbf{1.0000}  & \textbf{1.0000} \\
			\bottomrule
		\end{tabular}%
	}
	\\[3pt]
	\raggedright
	{\footnotesize \textit{Note:} Bold values indicate the highest scores in each row.}
	\label{tab:combined_results}
\end{table}

\begin{figure}[!htbp]
	\centering
	\begin{subfigure}[b]{0.19\textwidth}
		\includegraphics[width=\textwidth]{figures/occupy.png}
		\caption{}
	\end{subfigure}
	\begin{subfigure}[b]{0.19\textwidth}
		\includegraphics[width=\textwidth]{figures/targetandtemplate/shepp_target.png}
		\caption{ground truth}
	\end{subfigure}
	\begin{subfigure}[b]{0.19\textwidth}
		\includegraphics[width=\textwidth]{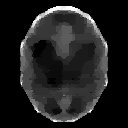}
		\caption{$\ATV^+$}
	\end{subfigure}
	\begin{subfigure}[b]{0.19\textwidth}
		\includegraphics[width=\textwidth]{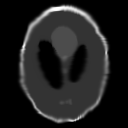}
		\caption{LDDMM}
	\end{subfigure}
	\begin{subfigure}[b]{0.19\textwidth}
		\includegraphics[width=\textwidth]{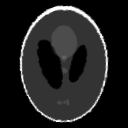}
		\caption{TBIR}
	\end{subfigure}
	
	
	\begin{subfigure}[b]{0.19\textwidth}
		\includegraphics[width=\textwidth]{figures/colorbar2.png}
		\caption{}
	\end{subfigure}
	\begin{subfigure}[b]{0.19\textwidth}
		\includegraphics[width=\textwidth]{figures/occupy.png}
		\caption{}
	\end{subfigure}
	\begin{subfigure}[b]{0.19\textwidth}
		\includegraphics[width=\textwidth]{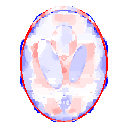}
		\caption{$\ATV^+$ error}
	\end{subfigure}
	\begin{subfigure}[b]{0.19\textwidth}
		\includegraphics[width=\textwidth]{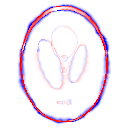}
		\caption{LDDMM error}
	\end{subfigure}
	\begin{subfigure}[b]{0.19\textwidth}
		\includegraphics[width=\textwidth]{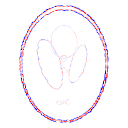}
		\caption{TBIR error}
	\end{subfigure}
	
	
	\begin{subfigure}[b]{0.19\textwidth}
		\includegraphics[width=\textwidth]{figures/occupy.png}
		\caption{}
	\end{subfigure}
	\begin{subfigure}[b]{0.19\textwidth}
		\includegraphics[width=\textwidth]{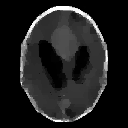}
		\caption{OT-ATV}
	\end{subfigure}
	\begin{subfigure}[b]{0.19\textwidth}
		\includegraphics[width=\textwidth]{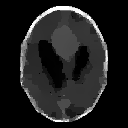}
		\caption{OT-WATV$_1$}
	\end{subfigure}
	\begin{subfigure}[b]{0.19\textwidth}
		\includegraphics[width=\textwidth]{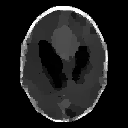}
		\caption{OT-WATV$_2$}
	\end{subfigure}
	\begin{subfigure}[b]{0.19\textwidth}
		\includegraphics[width=\textwidth]{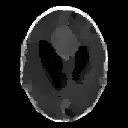}
		\caption{OT-WATV$_3$}
	\end{subfigure}
	
	
	\begin{subfigure}[b]{0.19\textwidth}
		\includegraphics[width=\textwidth]{figures/colorbar2.png}
		\caption{}
	\end{subfigure}
	\begin{subfigure}[b]{0.19\textwidth}
		\includegraphics[width=\textwidth]{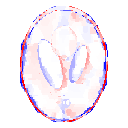}
		\caption{OT-ATV error}
	\end{subfigure}
	\begin{subfigure}[b]{0.19\textwidth}
		\includegraphics[width=\textwidth]{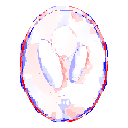}
		\caption{OT-WATV$_1$ error}
	\end{subfigure}
	\begin{subfigure}[b]{0.19\textwidth}
		\includegraphics[width=\textwidth]{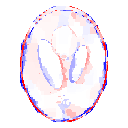}
		\caption{OT-WATV$_2$ error}
	\end{subfigure}
	\begin{subfigure}[b]{0.19\textwidth}
		\includegraphics[width=\textwidth]{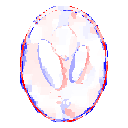}
		\caption{OT-WATV$_3$ error}
	\end{subfigure}
	\caption{The reconstructions of $\ATV^+$, LDDMM, TBIR, OT-ATV, OT-WATV$_1$, OT-WATV$_2$ and OT-WATV$_3$ on \textit{shepp} when the number of projection angles is 6. The even rows exhibit differences from the ground truth (blue indicates overestimation and red indicates underestimation). The model parameters are chosen as follows: $\ATV^+$: $\alpha = 0.002$; LDDMM: $\sigma = 2 \text{ (kernel size)}, \alpha = 10^{-6}$; TBIR: $\alpha = [0.5, 10]$; OT-ATV: $r = 10$; OT-WATV$_1$: $r = 10, \lambda = 110,\gamma = 5$; OT-WATV$_2$: $r = 10, \lambda = 200, \gamma = 5$; OT-WATV$_3$: $r = 10,\lambda = 0.002$. For OT-ATV and OT-WATV models, the initializations $\alpha_1(x) = \alpha_2(x) = 0.001$.}
	\label{fig:shepp6_results}
\end{figure}

\begin{figure}[!htbp]
	\centering
	\begin{subfigure}[b]{0.19\textwidth}
		\includegraphics[width=\textwidth]{figures/occupy.png}
		\caption{}
	\end{subfigure}
	\begin{subfigure}[b]{0.19\textwidth}
		\includegraphics[width=\textwidth]{figures/targetandtemplate/shepp_target.png}
		\caption{ground truth}
	\end{subfigure}
	\begin{subfigure}[b]{0.19\textwidth}
		\includegraphics[width=\textwidth]{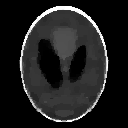}
		\caption{$\ATV^+$}
	\end{subfigure}
	\begin{subfigure}[b]{0.19\textwidth}
		\includegraphics[width=\textwidth]{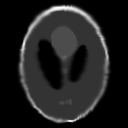}
		\caption{LDDMM}
	\end{subfigure}
	\begin{subfigure}[b]{0.19\textwidth}
		\includegraphics[width=\textwidth]{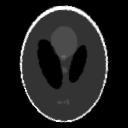}
		\caption{TBIR}
	\end{subfigure}
	
	
	\begin{subfigure}[b]{0.19\textwidth}
		\includegraphics[width=\textwidth]{figures/colorbar2.png}
		\caption{}
	\end{subfigure}
	\begin{subfigure}[b]{0.19\textwidth}
		\includegraphics[width=\textwidth]{figures/occupy.png}
		\caption{}
	\end{subfigure}
	\begin{subfigure}[b]{0.19\textwidth}
		\includegraphics[width=\textwidth]{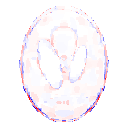}
		\caption{$\ATV^+$ error}
	\end{subfigure}
	\begin{subfigure}[b]{0.19\textwidth}
		\includegraphics[width=\textwidth]{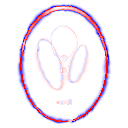}
		\caption{LDDMM error}
	\end{subfigure}
	\begin{subfigure}[b]{0.19\textwidth}
		\includegraphics[width=\textwidth]{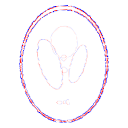}
		\caption{TBIR error}
	\end{subfigure}
	
	
	\begin{subfigure}[b]{0.19\textwidth}
		\includegraphics[width=\textwidth]{figures/occupy.png}
		\caption{}
	\end{subfigure}
	\begin{subfigure}[b]{0.19\textwidth}
		\includegraphics[width=\textwidth]{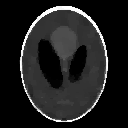}
		\caption{OT-ATV}
	\end{subfigure}
	\begin{subfigure}[b]{0.19\textwidth}
		\includegraphics[width=\textwidth]{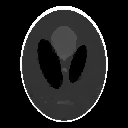}
		\caption{OT-WATV$_1$}
	\end{subfigure}
	\begin{subfigure}[b]{0.19\textwidth}
		\includegraphics[width=\textwidth]{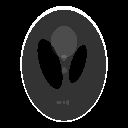}
		\caption{OT-WATV$_2$}
	\end{subfigure}
	\begin{subfigure}[b]{0.19\textwidth}
		\includegraphics[width=\textwidth]{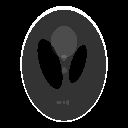}
		\caption{OT-WATV$_3$}
	\end{subfigure}
	
	\begin{subfigure}[b]{0.19\textwidth}
		\includegraphics[width=\textwidth]{figures/colorbar2.png}
		\caption{}
	\end{subfigure}
	\begin{subfigure}[b]{0.19\textwidth}
		\includegraphics[width=\textwidth]{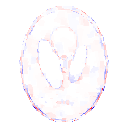}
		\caption{OT-ATV error}
	\end{subfigure}
	\begin{subfigure}[b]{0.19\textwidth}
		\includegraphics[width=\textwidth]{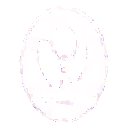}
		\caption{OT-WATV$_1$ error}
	\end{subfigure}
	\begin{subfigure}[b]{0.19\textwidth}
		\includegraphics[width=\textwidth]{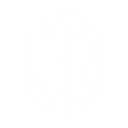}
		\caption{OT-WATV$_2$ error}
	\end{subfigure}
	\begin{subfigure}[b]{0.19\textwidth}
		\includegraphics[width=\textwidth]{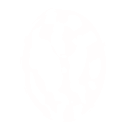}
		\caption{OT-WATV$_3$ error}
	\end{subfigure}
	
	\caption{The reconstructions of $\ATV^+$, LDDMM, TBIR, OT-ATV, OT-WATV$_1$, OT-WATV$_2$ and OT-WATV$_3$ on \textit{shepp} when the number of projection angles is 9. The even rows exhibit differences from the ground truth (blue indicates overestimation and red indicates underestimation). The model parameters are chosen as follows: $\ATV^+$: $\alpha = 0.002$; LDDMM: $\sigma = 2, \alpha = 10^{-6}$; TBIR: $\alpha = [0.5, 10] $; OT-ATV: $r = 10$; OT-WATV$_1$: $r = 10, \lambda = 110,\gamma = 5$; OT-WATV$_2$: $r = 10, \lambda = 200, \gamma = 5$; OT-WATV$_3$: $r = 10,\lambda = 0.002$. For OT-ATV and OT-WATV models, the initializations $\alpha_1(x) = \alpha_2(x) = 0.001$.}
	\label{fig:shepp9_results}
\end{figure}

\begin{figure}[!htbp]
	\centering
	\begin{subfigure}{0.31\textwidth}
		\centering
		\includegraphics[width=\linewidth]{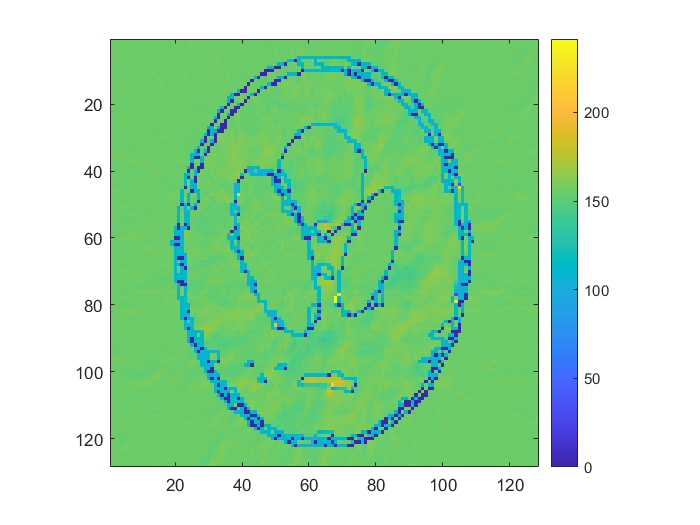}
		\caption{ OT-WATV$_1$}
	\end{subfigure}
	\begin{subfigure}{0.31\textwidth}
		\centering
		\includegraphics[width=\linewidth]{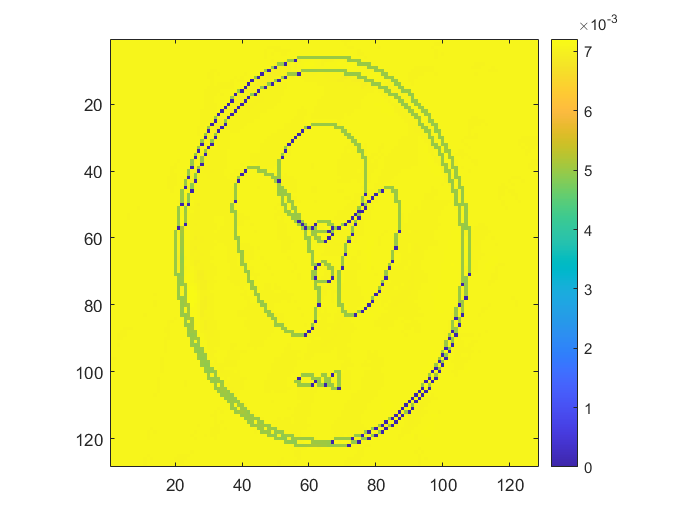}
		\caption{OT-WATV$_2$}
	\end{subfigure}
	\begin{subfigure}{0.31\textwidth}
		\centering
		\includegraphics[width=\linewidth]{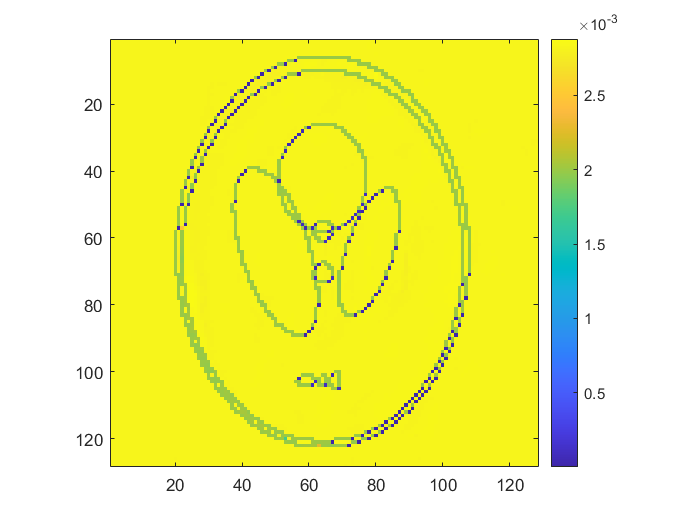}
		\caption{OT-WATV$_3$}
	\end{subfigure}
	\caption{Visualization of the weight of WATV term in OT-WATV models for \textit{shepp} under 9 projection angles.}
	\label{fig:visual_WATV}
\end{figure}

First, we present experimental results on the \textit{shepp} image with 6 and 9 projection angles, and the reconstructions and the error maps for the compared methods are shown in Figures \ref{fig:shepp6_results} and \ref{fig:shepp9_results}. For 6 projection angles, we observe that $\ATV^+$ performs poorly and fails to recover meaningful structural details, whereas our proposed OT-ATV leverages the OT term to improve image quality; however, the results remain somewhat blurry. Since the initial reconstruction is already poor, the adaptive TV weights do not yield further improvement; all three OT-WATV variants show slightly clearer edges but lack structural recovery. Returning to the LDDMM and TBIR approaches, the reconstructions exhibit good structure, particularly for TBIR, whose result is close to the ground truth. In general, these two diffeomorphism based models can perform well and robustly even for the very sparse-view CT reconstructions. These can further be verified by PSNR and SSIM values; see Table \ref{tab:combined_results}. TBIR achieves the highest PSNR and SSIM among all methods, with its SSIM approaching 0.95. LDDMM ranks second in SSIM but has a lower PSNR. When the number of projection angles is increased to 9, as shown in Table \ref{tab:combined_results} again, $\ATV^+$ maintains stable performance with an SSIM of 0.9216, whereas the PSNR values of LDDMM and TBIR are slightly lower. OT-ATV leads to numerical improvement in both SSIM and PSNR, and OT-WATV further enhances the reconstruction, with OT-WATV$_2$ and OT-WATV$_3$ reaching SSIM values of 1.0. Correspondingly, Figure \ref{fig:shepp9_results} shows that $\ATV^+$ reconstructs structural details better in this case, and LDDMM and TBIR still perform stably and recover the image well. As one can see, the OT-ATV yields modest improvements by incorporating the template prior. Moreover, OT-WATV$_2$ and OT-WATV$_3$ can almost perfectly reconstruct \textit{shepp}. This indicates that the image-gradient-based weighting function is suitable for edge reconstruction. From our experimental testing, it is evident that OT-WATV is effective only when the initial reconstruction quality is already acceptable; in such cases, adaptive weighting of the ATV can significantly enhance the final reconstruction performance. 
Finally, Figure \ref{fig:visual_WATV} illustrates the visualized weights of the WATV terms of the three reconstructions under 9 projection angles. As shown, the main structures of \textit{shepp} are clearly outlined in three images. Specifically, WATV weights are significantly lower in edge regions, but remain stable in smooth regions, demonstrating that our weight update strategy successfully captures, preserves, and enhances image edges. Furthermore, the weight directly impacts reconstruction quality: both OT-WATV$_2$ and OT-WATV$_3$ achieve a weight distribution nearly identical to the ground truth, resulting in the highest reconstruction quality. 

\begin{figure}[!htbp]
	\centering
	\begin{subfigure}[b]{0.19\textwidth}
		\includegraphics[width=\textwidth]{figures/occupy.png}
		\caption{}
	\end{subfigure}
	\begin{subfigure}[b]{0.19\textwidth}
		\includegraphics[width=\textwidth]{figures/targetandtemplate/forbild_target.png}
		\caption{ground truth}
	\end{subfigure}
	\begin{subfigure}[b]{0.19\textwidth}
		\includegraphics[width=\textwidth]{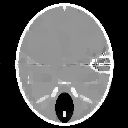}
		\caption{$\ATV^+$}
	\end{subfigure}
	\begin{subfigure}[b]{0.19\textwidth}
		\includegraphics[width=\textwidth]{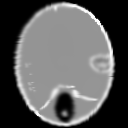}
		\caption{LDDMM}
	\end{subfigure}
	\begin{subfigure}[b]{0.19\textwidth}
		\includegraphics[width=\textwidth]{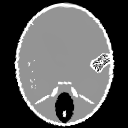}
		\caption{TBIR}
	\end{subfigure}
	
	
	\begin{subfigure}[b]{0.19\textwidth}
		\includegraphics[width=\textwidth]{figures/colorbar2.png}
		\caption{}
	\end{subfigure}
	\begin{subfigure}[b]{0.19\textwidth}
		\includegraphics[width=\textwidth]{figures/occupy.png}
		\caption{}
	\end{subfigure}
	\begin{subfigure}[b]{0.19\textwidth}
		\includegraphics[width=\textwidth]{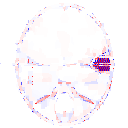}
		\caption{$\ATV^+$ error}
	\end{subfigure}
	\begin{subfigure}[b]{0.19\textwidth}
		\includegraphics[width=\textwidth]{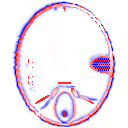}
		\caption{LDDMM error}
	\end{subfigure}
	\begin{subfigure}[b]{0.19\textwidth}
		\includegraphics[width=\textwidth]{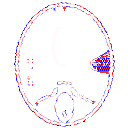}
		\caption{TBIR error}
	\end{subfigure}
	
	
	\begin{subfigure}[b]{0.19\textwidth}
		\includegraphics[width=\textwidth]{figures/occupy.png}
		\caption{}
	\end{subfigure}
	\begin{subfigure}[b]{0.19\textwidth}
		\includegraphics[width=\textwidth]{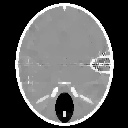}
		\caption{OT-ATV}
	\end{subfigure}
	\begin{subfigure}[b]{0.19\textwidth}
		\includegraphics[width=\textwidth]{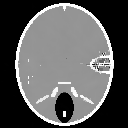}
		\caption{OT-WATV$_1$}
	\end{subfigure}
	\begin{subfigure}[b]{0.19\textwidth}
		\includegraphics[width=\textwidth]{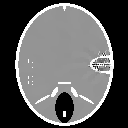}
		\caption{OT-WATV$_2$}
	\end{subfigure}
	\begin{subfigure}[b]{0.19\textwidth}
		\includegraphics[width=\textwidth]{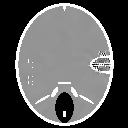}
		\caption{OT-WATV$_3$}
	\end{subfigure}
	
	\begin{subfigure}[b]{0.19\textwidth}
		\includegraphics[width=\textwidth]{figures/colorbar2.png}
		\caption{}
	\end{subfigure}
	\begin{subfigure}[b]{0.19\textwidth}
		\includegraphics[width=\textwidth]{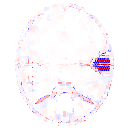}
		\caption{OT-ATV error}
	\end{subfigure}
	\begin{subfigure}[b]{0.19\textwidth}
		\includegraphics[width=\textwidth]{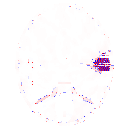}
		\caption{OT-WATV$_1$ error}
	\end{subfigure}
	\begin{subfigure}[b]{0.19\textwidth}
		\includegraphics[width=\textwidth]{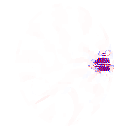}
		\caption{OT-WATV$_2$ error}
	\end{subfigure}
	\begin{subfigure}[b]{0.19\textwidth}
		\includegraphics[width=\textwidth]{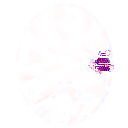}
		\caption{OT-WATV$_3$ error}
	\end{subfigure}
	
	\caption{The reconstructions of $\ATV^+$, LDDMM, TBIR, OT-ATV, OT-WATV$_1$, OT-WATV$_2$ and OT-WATV$_3$ on \textit{forbild} when the number of projection angles is 10. The even rows exhibit differences from the ground truth (blue indicates overestimation and red indicates underestimation). The model parameters are chosen as follows: $\ATV^+$: $\alpha = 0.01$; LDDMM: $\sigma = 2, \alpha = 10^{-6}$; TBIR: $\alpha = [2, 10] $; OT-ATV: $r = 10$; OT-WATV$_1$: $r = 10, \lambda = 400,\gamma = 5$; OT-WATV$_2$: $r = 10, \lambda = 600, \gamma = 3$; OT-WATV$_3$: $r = 10, \lambda = 0.001$. For OT-ATV and OT-WATV models, the initializations $\alpha_1(x) = \alpha_2(x) = 0.002$.}
	\label{fig:forbild10_results}
\end{figure}

\begin{figure}[!htbp]
	\centering
	\begin{subfigure}[b]{0.19\textwidth}
		\includegraphics[width=\textwidth]{figures/occupy.png}
		\caption{}
	\end{subfigure}
	\begin{subfigure}[b]{0.19\textwidth}
d		\includegraphics[width=\textwidth]{figures/targetandtemplate/NCAT_target.png}
		\caption{ground truth}
	\end{subfigure}
	\begin{subfigure}[b]{0.19\textwidth}
		\includegraphics[width=\textwidth]{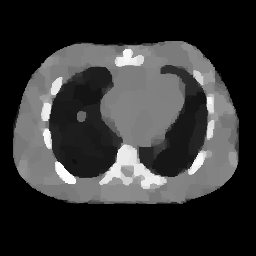}
		\caption{$\ATV^+$}
	\end{subfigure}
	\begin{subfigure}[b]{0.19\textwidth}
		\includegraphics[width=\textwidth]{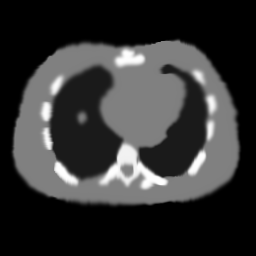}
		\caption{LDDMM}
	\end{subfigure}
	\begin{subfigure}[b]{0.19\textwidth}
		\includegraphics[width=\textwidth]{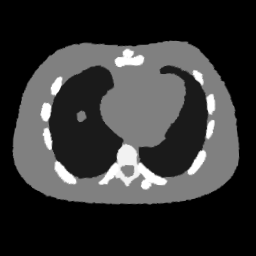}
		\caption{TBIR}
	\end{subfigure}
	
	
	\begin{subfigure}[b]{0.19\textwidth}
		\includegraphics[width=\textwidth]{figures/colorbar2.png}
		\caption{}
	\end{subfigure}
	\begin{subfigure}[b]{0.19\textwidth}
		\includegraphics[width=\textwidth]{figures/occupy.png}
		\caption{}
	\end{subfigure}
	\begin{subfigure}[b]{0.19\textwidth}
		\includegraphics[width=\textwidth]{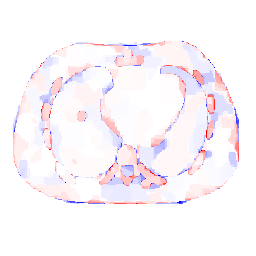}
		\caption{$\ATV^+$ error}
	\end{subfigure}
	\begin{subfigure}[b]{0.19\textwidth}
		\includegraphics[width=\textwidth]{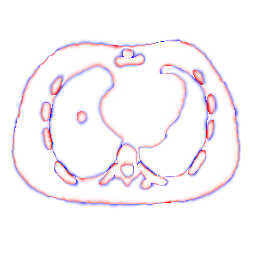}
		\caption{LDDMM error}
	\end{subfigure}
	\begin{subfigure}[b]{0.19\textwidth}
		\includegraphics[width=\textwidth]{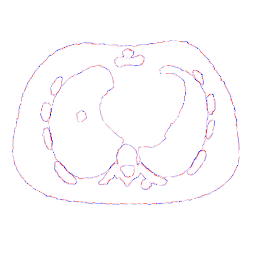}
		\caption{TBIR error}
	\end{subfigure}
	
	
	\begin{subfigure}[b]{0.19\textwidth}
		\includegraphics[width=\textwidth]{figures/occupy.png}
		\caption{}
	\end{subfigure}
	\begin{subfigure}[b]{0.19\textwidth}
		\includegraphics[width=\textwidth]{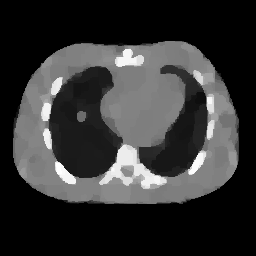}
		\caption{OT-ATV}
	\end{subfigure}
	\begin{subfigure}[b]{0.19\textwidth}
		\includegraphics[width=\textwidth]{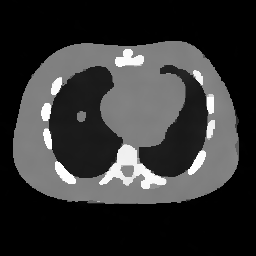}
		\caption{OT-WATV$_1$}
	\end{subfigure}
	\begin{subfigure}[b]{0.19\textwidth}
		\includegraphics[width=\textwidth]{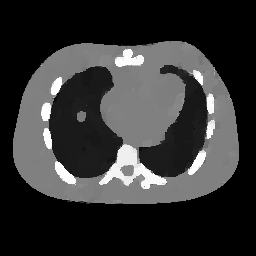}
		\caption{OT-WATV$_2$}
	\end{subfigure}
	\begin{subfigure}[b]{0.19\textwidth}
		\includegraphics[width=\textwidth]{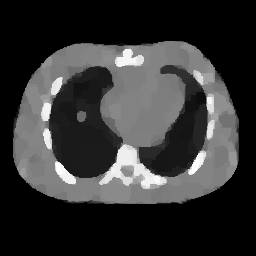}
		\caption{OT-WATV$_3$}
	\end{subfigure}
	
	\begin{subfigure}[b]{0.19\textwidth}
		\includegraphics[width=\textwidth]{figures/colorbar2.png}
		\caption{}
	\end{subfigure}
	\begin{subfigure}[b]{0.19\textwidth}
		\includegraphics[width=\textwidth]{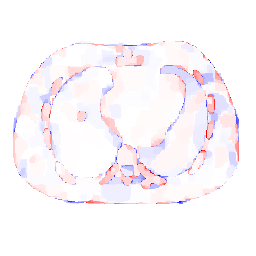}
		\caption{OT-ATV error}
	\end{subfigure}
	\begin{subfigure}[b]{0.19\textwidth}
		\includegraphics[width=\textwidth]{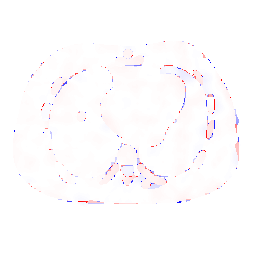}
		\caption{OT-WATV$_1$ error}
	\end{subfigure}
	\begin{subfigure}[b]{0.19\textwidth}
		\includegraphics[width=\textwidth]{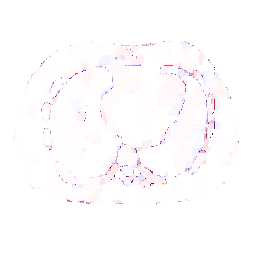}
		\caption{OT-WATV$_2$ error}
	\end{subfigure}
	\begin{subfigure}[b]{0.19\textwidth}
		\includegraphics[width=\textwidth]{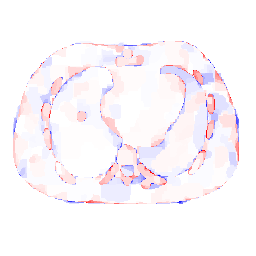}
		\caption{OT-WATV$_3$ error}
	\end{subfigure}
	
	\caption{The reconstructions of $\ATV^+$, LDDMM, TBIR, OT-ATV, OT-WATV$_1$, OT-WATV$_2$ and OT-WATV$_3$ on \textit{NCAT} when the number of projection angles is 8. The even rows exhibit differences from the ground truth (blue indicates overestimation and red indicates underestimation). The model parameters are chosen as follows: $\ATV^+$: $\alpha = 0.002$; LDDMM: $\sigma = 2, \alpha = 10^{-6}$; TBIR: $\alpha = [0.5, 10] $; OT-ATV: $r = 10$ ; OT-WATV$_1$: $r = 10, \lambda = 800,\gamma = 5$; OT-WATV$_2$: $r = 10,\lambda = 80, \gamma = 70$; OT-WATV$_3$: $r = 10, \lambda = 0.002$. For OT-ATV and OT-WATV models, the initializations $\alpha_1(x) = \alpha_2(x) = 0.005$.}
	\label{fig:NCAT8_results}
\end{figure}

\begin{figure}[!htbp]
	\centering
	\begin{subfigure}[b]{0.19\textwidth}
		\includegraphics[width=\textwidth]{figures/occupy.png}
		\caption{}
	\end{subfigure}
	\begin{subfigure}[b]{0.19\textwidth}
		\includegraphics[width=\textwidth]{figures/targetandtemplate/brain_target.png}
		\caption{ground truth}
	\end{subfigure}
	\begin{subfigure}[b]{0.19\textwidth}
		\includegraphics[width=\textwidth]{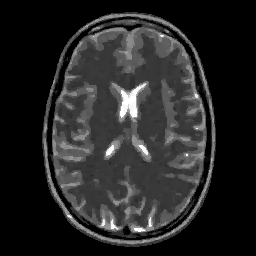}
		\caption{$\ATV^+$}
	\end{subfigure}
	\begin{subfigure}[b]{0.19\textwidth}
		\includegraphics[width=\textwidth]{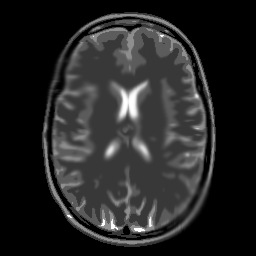}
		\caption{LDDMM}
	\end{subfigure}
	\begin{subfigure}[b]{0.19\textwidth}
		\includegraphics[width=\textwidth]{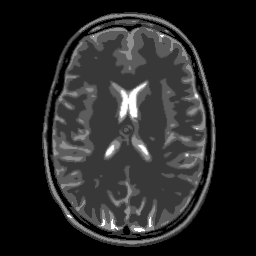}
		\caption{TBIR}
	\end{subfigure}
	
	
	\begin{subfigure}[b]{0.19\textwidth}
		\includegraphics[width=\textwidth]{figures/colorbar2.png}
		\caption{}
	\end{subfigure}
	\begin{subfigure}[b]{0.19\textwidth}
		\includegraphics[width=\textwidth]{figures/occupy.png}
		\caption{}
	\end{subfigure}
	\begin{subfigure}[b]{0.19\textwidth}
		\includegraphics[width=\textwidth]{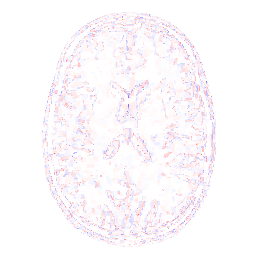}
		\caption{$\ATV^+$ error}
	\end{subfigure}
	\begin{subfigure}[b]{0.19\textwidth}
		\includegraphics[width=\textwidth]{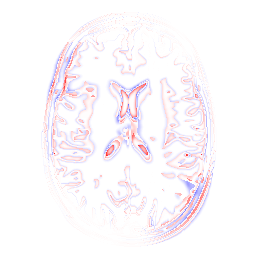}
		\caption{LDDMM error}
	\end{subfigure}
	\begin{subfigure}[b]{0.19\textwidth}
		\includegraphics[width=\textwidth]{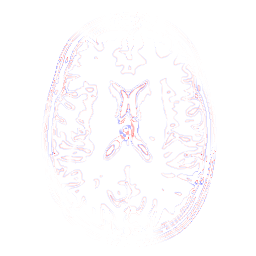}
		\caption{TBIR error}
	\end{subfigure}
	
	\begin{subfigure}[b]{0.19\textwidth}
		\includegraphics[width=\textwidth]{figures/occupy.png}
		\caption{}
	\end{subfigure}
	\begin{subfigure}[b]{0.19\textwidth}
		\includegraphics[width=\textwidth]{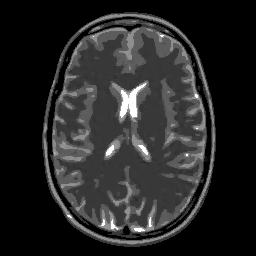}
		\caption{OT-ATV}
	\end{subfigure}
	\begin{subfigure}[b]{0.19\textwidth}
		\includegraphics[width=\textwidth]{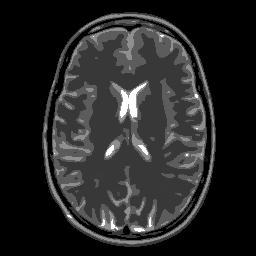}
		\caption{OT-WATV$_1$}
	\end{subfigure}
	\begin{subfigure}[b]{0.19\textwidth}
		\includegraphics[width=\textwidth]{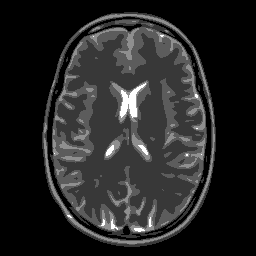}
		\caption{OT-WATV$_2$}
	\end{subfigure}
	\begin{subfigure}[b]{0.19\textwidth}
		\includegraphics[width=\textwidth]{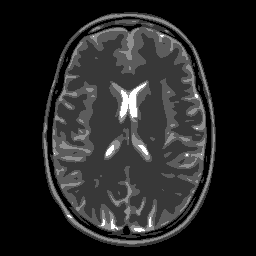}
		\caption{OT-WATV$_3$}
	\end{subfigure}
	
	\begin{subfigure}[b]{0.19\textwidth}
		\includegraphics[width=\textwidth]{figures/colorbar2.png}
		\caption{}
	\end{subfigure}
	\begin{subfigure}[b]{0.19\textwidth}
		\includegraphics[width=\textwidth]{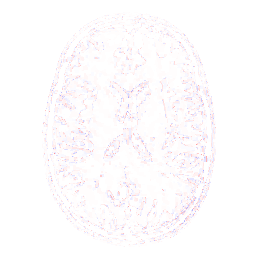}
		\caption{OT-ATV error}
	\end{subfigure}
	\begin{subfigure}[b]{0.19\textwidth}
		\includegraphics[width=\textwidth]{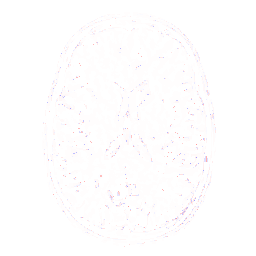}
		\caption{OT-WATV$_1$ error}
	\end{subfigure}
	\begin{subfigure}[b]{0.19\textwidth}
		\includegraphics[width=\textwidth]{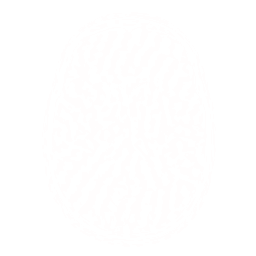}
		\caption{OT-WATV$_2$ error}
	\end{subfigure}
	\begin{subfigure}[b]{0.19\textwidth}
		\includegraphics[width=\textwidth]{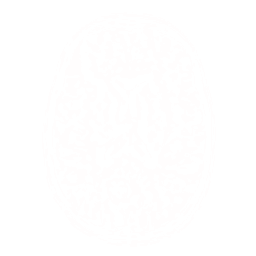}
		\caption{OT-WATV$_3$ error}
	\end{subfigure}
	
	\caption{The reconstructions of $\ATV^+$, LDDMM, TBIR, OT-ATV, OT-WATV$_1$, OT-WATV$_2$ and OT-WATV$_3$ on \textit{brain} when the number of projection angles is 36. The even rows exhibit differences from the ground truth (blue indicates overestimation and red indicates underestimation). The model parameters are chosen as follows: $\ATV^+$: $\alpha = 0.0001$; LDDMM: $\sigma = 2, \alpha = 10^{-6}$; TBIR: $\alpha = [1, 10]$; OT-ATV: $r = 10$; OT-WATV$_1$: $r = 10, \lambda = 300,\gamma = 5$; OT-WATV$_2$: $r = 10, \lambda = 2000, \gamma = 1$; OT-WATV$_3$: $r = 10,\lambda = 0.0005$. For OT-ATV and OT-WATV models, the initializations $\alpha_1(x) = \alpha_2(x) = 0.0001$.}
	\label{fig:brain36_results}
\end{figure}

Then we briefly evaluate the reconstruction performance of the compared methods on the remaining three test images: \textit{forbild}, \textit{NCAT}, and \textit{brain}, with the corresponding reconstruction images and error maps shown in Figures \ref{fig:forbild10_results}–\ref{fig:brain36_results}. For \textit{forbild}, results with 10 sampling angles are presented; as illustrated in Figure \ref{fig:forbild10_results}, the integration of the OT term significantly enhances reconstruction quality, and all three OT-WATV variants outperform the remaining models. However, the error maps reveal that fine structures on the right side of the image cannot be accurately recovered, and such unsatisfactory phenomenon also occurs in both LDDMM and TBIR, which both still perform poorly along image edges. Regarding \textit{NCAT}, we present results for 8 projection angles in Figure \ref{fig:NCAT8_results}. All our proposed models perform stably, with only OT-WATV$_3$ showing slightly inferior performance. From the error maps, it is evident that LDDMM and TBIR perform poorly near image boundaries, whereas our method handles these boundaries more effectively. Finally, for \textit{brain}, due to its higher complexity and richer details, results with 36 projection angles are presented. In this case, the model we proposed comprehensively outperforms others in all results, with OT-WATV$_2$ and OT-WATV$_3$ achieving almost perfect reconstructions, while TBIR still exhibits apparent errors along the boundaries, as shown in Figure \ref{fig:brain36_results}. A comprehensive quantitative comparisons of these three test cases, including PSNR and SSIM values, are presented again in Table \ref{tab:combined_results}.

\subsection{Noisy case}
In this subsection, we present the experimental results in the noisy case. To simulate measurement noise, Gaussian noise is added to the projection data. For noise-free measurement $f$, the noisy measurement $f_{\mathrm{noise}}$ is computed by $f_{\mathrm{noise}} = f + \delta$ , where $\delta$ is zero mean Gaussian noise at level $0.001\|f\|_\infty$ and $0.003\|f\|_\infty$, respectively. 

\begin{figure}[!htbp]
	\centering

	\begin{subfigure}[b]{0.19\textwidth}
		\includegraphics[width=\textwidth]{figures/occupy.png}
		\caption{}
	\end{subfigure}
	\begin{subfigure}[b]{0.19\textwidth}
		\includegraphics[width=\textwidth]{figures/targetandtemplate/shepp_target.png}
		\caption{ground truth}
	\end{subfigure}
	\begin{subfigure}[b]{0.19\textwidth}
		\includegraphics[width=\textwidth]{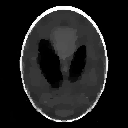}
		\caption{$\ATV^+$}
	\end{subfigure}
	\begin{subfigure}[b]{0.19\textwidth}
		\includegraphics[width=\textwidth]{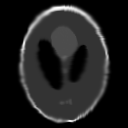}
		\caption{LDDMM}
	\end{subfigure}
	\begin{subfigure}[b]{0.19\textwidth}
		\includegraphics[width=\textwidth]{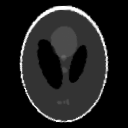}
		\caption{TBIR}
	\end{subfigure}
	
	\begin{subfigure}[b]{0.19\textwidth}
		\includegraphics[width=\textwidth]{figures/colorbar2.png}
		\caption{}
	\end{subfigure}
	\begin{subfigure}[b]{0.19\textwidth}
		\includegraphics[width=\textwidth]{figures/occupy.png}
		\caption{}
	\end{subfigure}
	\begin{subfigure}[b]{0.19\textwidth}
		\includegraphics[width=\textwidth]{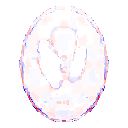}
		\caption{$\ATV^+$ error}
	\end{subfigure}
	\begin{subfigure}[b]{0.19\textwidth}
		\includegraphics[width=\textwidth]{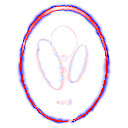}
		\caption{LDDMM error}
	\end{subfigure}
	\begin{subfigure}[b]{0.19\textwidth}
		\includegraphics[width=\textwidth]{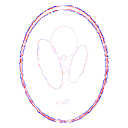}
		\caption{TBIR error}
	\end{subfigure}
	
	\begin{subfigure}[b]{0.19\textwidth}
		\includegraphics[width=\textwidth]{figures/occupy.png}
		\caption{}
	\end{subfigure}
	\begin{subfigure}[b]{0.19\textwidth}
		\includegraphics[width=\textwidth]{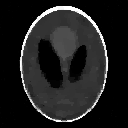}
		\caption{OT-ATV}
	\end{subfigure}
	\begin{subfigure}[b]{0.19\textwidth}
		\includegraphics[width=\textwidth]{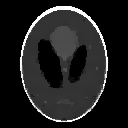}
		\caption{OT-WATV$_1$}
	\end{subfigure}
	\begin{subfigure}[b]{0.19\textwidth}
		\includegraphics[width=\textwidth]{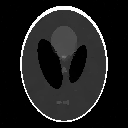}
		\caption{OT-WATV$_2$}
	\end{subfigure}
	\begin{subfigure}[b]{0.19\textwidth}
		\includegraphics[width=\textwidth]{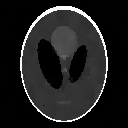}
		\caption{OT-WATV$_3$}
	\end{subfigure}
	
	\begin{subfigure}[b]{0.19\textwidth}
		\includegraphics[width=\textwidth]{figures/colorbar2.png}
		\caption{}
	\end{subfigure}
	\begin{subfigure}[b]{0.19\textwidth}
		\includegraphics[width=\textwidth]{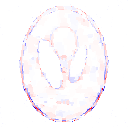}
		\caption{OT-ATV error}
	\end{subfigure}
	\begin{subfigure}[b]{0.19\textwidth}
		\includegraphics[width=\textwidth]{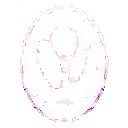}
		\caption{OT-WATV$_1$ error}
	\end{subfigure}
	\begin{subfigure}[b]{0.19\textwidth}
		\includegraphics[width=\textwidth]{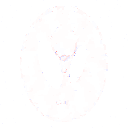}
		\caption{OT-WATV$_2$ error}
	\end{subfigure}
	\begin{subfigure}[b]{0.19\textwidth}
		\includegraphics[width=\textwidth]{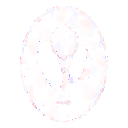}
		\caption{OT-WATV$_3$ error}
	\end{subfigure}
	
	\caption{The reconstructions of $\ATV^+$, LDDMM, TBIR, OT-ATV, OT-WATV$_1$, OT-WATV$_2$ and OT-WATV$_3$ on image \textit{shepp} when the number of projection angles is 9 and noise level $0.001\|f\|_\infty$. The even rows exhibit differences from the ground truth (blue indicates overestimation and red indicates underestimation). The model parameters are chosen as follows: $\ATV^+$: $\alpha = 0.002$ ; LDDMM: $\sigma = 2, \alpha = 10^{-6}$; TBIR: $\alpha = [0.5, 10] $; OT-ATV: $r = 10$; OT-WATV$_1$: $r = 10, \lambda = 150,\gamma = 5$; OT-WATV$_2$: $r = 10,\lambda = 300, \gamma = 6$; OT-WATV$_3$: $r = 10,\lambda = 0.001$. For OT-ATV and OT-WATV models, the initializations $\alpha_1(x) = \alpha_2(x) = 0.002$.}
	\label{fig:noise_0.001}
\end{figure}

Table \ref{tab:combined_results_noise1} and \ref{tab:combined_results_noise3} exhibit the PSNR and SSIM values for the \textit{shepp}, \textit{forbild}, \textit{NCAT}, and \textit{brain} under the two noise levels above. At the lower noise level, our proposed method can maintain high-quality results, which indicates that integrating the OT term and employing a proper weight-updating strategy are beneficial for performance. With optimized weights, our approach achieves results comparable or superior to those of TBIR. Figure \ref{fig:noise_0.001} illustrates the comparisons of \textit{shepp}. While $\ATV^+$ struggles to recover accurately in the presence of noise, sequentially incorporating the OT and WATV terms effectively mitigates artifacts. Specifically, the OT-WATV$_2$ variant yields the best visual performance and the highest PSNR and SSIM value, as further corroborated by the error maps. Meanwhile, LDDMM and TBIR also exhibit strong robustness at this noise level, preserving image structures well except near the boundaries. Moreover, as shown in Table \ref{tab:combined_results_noise3} under the more severe noise case of $0.003\|f\|_\infty$, diffeomorphism-based methods like TBIR and LDDMM demonstrate superior stability and show almost no degradation compared to the low-noise scenario, which indicates that the topology-preserving model is robust to noise. TBIR achieves the best results on \textit{NCAT} and \textit{brain} images, whereas our proposed method performs worse on these two images. 

\begin{table}[!htbp]
	\centering
	\caption{The reconstruction results of $\text{ATV}^+$, LDDMM, TBIR, OT-ATV, OT-WATV$_1$, OT-WATV$_2$ and OT-WATV$_3$ on images \textit{shepp}, \textit{forbild}, \textit{NCAT} and \textit{brain} with different projection angles when noise level is $0.001\|f\|_\infty$.}
	\resizebox{\linewidth}{!}{
		\begin{tabular}{c c c c c c c c c c}
			\toprule
			picture & angles & & \multicolumn{1}{c}{$\text{ATV}^+$} & LDDMM & TBIR & OT-ATV & OT-WATV$_1$ & OT-WATV$_2$ & OT-WATV$_3$ \\
			\midrule
			\multirow{2}{*}{\textit{shepp}} 
			& \multirow{2}{*}{9} 
			& PSNR      & 26.47  & 19.21  & 24.68 & 28.27  & 30.50  & \textbf{43.76}  & 36.99 \\
			&  & SSIM   & 0.9187 & 0.8326 & 0.9604 & 0.9402 & 0.9600 & \textbf{0.9932} & 0.9761 \\
			\midrule
			\multirow{2}{*}{\textit{forbild}} 
			& \multirow{2}{*}{10} 
			& PSNR      & 23.92  & 18.27  & 21.89 & 24.08  & \textbf{24.55}  & 24.40  & 24.26 \\
			&  & SSIM   & 0.9225 & 0.7860 & 0.9373 & 0.9215 & \textbf{0.9574} & 0.9460 & 0.9411 \\
			\midrule
			\multirow{2}{*}{\textit{NCAT}} 
			& \multirow{2}{*}{8} 
			& PSNR      & 25.84  & 24.71  & 28.68 & 26.52  & 29.10  & \textbf{29.82}  & 26.14 \\
			&  & SSIM   & 0.9129 & 0.8975 & 0.9650 & 0.9227 & 0.9686 & \textbf{0.9714} & 0.9130 \\
			\midrule
			\multirow{2}{*}{\textit{brain}} 
			& \multirow{2}{*}{36} 
			& PSNR     & 30.47   & 28.93   & \textbf{34.98} & 33.60   & 34.82   & 34.44   & 34.58 \\
			&  & SSIM  & 0.9416  & 0.9254  & \textbf{0.9795} & 0.9636  & 0.9776  & 0.9749  & 0.9770 \\
			\bottomrule
		\end{tabular}%
	}
	\\[3pt]
	\raggedright
	{\footnotesize \textit{Note:} Bold values indicate the highest scores in each row.}
	\label{tab:combined_results_noise1}
\end{table}

\begin{table}[!htbp]
	\centering
	\caption{The reconstruction results of $\text{ATV}^+$, LDDMM, TBIR, OT-ATV, OT-WATV$_1$, OT-WATV$_2$ and OT-WATV$_3$ on images \textit{shepp}, \textit{forbild}, \textit{NCAT} and \textit{brain} with different projection angles when noise level is $0.003\|f\|_\infty$.}
	\resizebox{\linewidth}{!}{
		\begin{tabular}{c c c c c c c c c c}
			\toprule
			picture & angles & & \multicolumn{1}{c}{$\text{ATV}^+$} & LDDMM & TBIR & OT-ATV & OT-WATV$_1$ & OT-WATV$_2$ & OT-WATV$_3$ \\
			\midrule
			\multirow{2}{*}{\textit{shepp}} 
			& \multirow{2}{*}{9} 
			& PSNR      & 25.65  & 19.22  & 24.55 & 27.63  & 29.68  & \textbf{37.27}  & 33.09 \\
			&  & SSIM   & 0.9116 & 0.8329 & 0.9581 & 0.9255 & 0.9460 & \textbf{0.9800} & 0.9544 \\
			\midrule
			\multirow{2}{*}{\textit{forbild}} 
			& \multirow{2}{*}{10} 
			& PSNR      & 23.28  & 18.27  & 21.44 & 23.34  & 23.74  & \textbf{23.82}  & 23.02 \\
			&  & SSIM   & 0.8981 & 0.7856 & 0.9289 & 0.8951 & 0.9389 & \textbf{0.9356} & 0.8813 \\
			\midrule
			\multirow{2}{*}{\textit{NCAT}} 
			& \multirow{2}{*}{8} 
			& PSNR      & 24.48  & 24.69  & \textbf{28.56} & 25.34  & 26.47  & 26.98  & 25.08 \\
			&  & SSIM   & 0.8901 & 0.8974 & \textbf{0.9642} & 0.8990 & 0.9464 & 0.9475 & 0.8898 \\
			\midrule
			\multirow{2}{*}{\textit{brain}} 
			& \multirow{2}{*}{36} 
			& PSNR      & 28.60  & 28.91  & \textbf{34.60} & 30.79  & 30.14  & 30.01 & 29.36 \\
			&  & SSIM      & 0.9124  & 0.9252  & \textbf{0.9779} & 0.9278  & 0.9250  & 0.9201  & 0.9213 \\
			\bottomrule
		\end{tabular}%
	}
	\\[3pt]
	\raggedright
	{\footnotesize \textit{Note:} Bold values indicate the highest scores in each row.}
	\label{tab:combined_results_noise3}
\end{table}

\subsection{Topology change case}

\begin{figure}[!htbp]
	\centering
	\begin{subfigure}{0.28\textwidth}
		\centering
		\includegraphics[width=\linewidth]{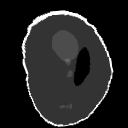}
		\caption{First new template of \textit{shepp}}
	\end{subfigure}
	\begin{subfigure}{0.28\textwidth}
		\centering
		\includegraphics[width=\linewidth]{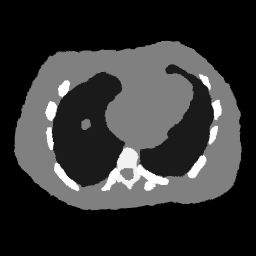}
		\caption{New template of \textit{NCAT}}
		\label{fig:NCAT_template2}
	\end{subfigure}
	\begin{subfigure}{0.28\textwidth}
		\centering
		\includegraphics[width=\linewidth]{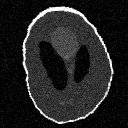}
		\caption{Second new template of \textit{shepp}}
	\end{subfigure}
	\caption{New template images of different topology.}
	\label{fig:template3}
\end{figure}

Here, we present the reconstruction results obtained when the template image topology changes. It should be noted that our proposed model does not preserve topology, and therefore does not require the template and target image to share the same topological structure. In contrast, both LDDMM and TBIR rely on this assumption. Figure \ref{fig:template3} illustrates three types of new template images: the first is the \textit{shepp} template with a large black region removed; the second is the \textit{NCAT} template with a large white region removed; and the third is the \textit{shepp} template with intensity changes corrupted by Gaussian noise.

\begin{figure}[htbp]
	\centering
	\begin{subfigure}[b]{0.19\textwidth}
		\includegraphics[width=\textwidth]{figures/targetandtemplate/shepp_template2.png}
		\caption{Template}
	\end{subfigure}
	\begin{subfigure}[b]{0.19\textwidth}
		\includegraphics[width=\textwidth]{figures/targetandtemplate/shepp_target.png}
		\caption{ground truth}
	\end{subfigure}
	\begin{subfigure}[b]{0.19\textwidth}
		\includegraphics[width=\textwidth]{figures/shepp/shepp_9_pictures/shepp_9_TV/shepp_9_TV.png}
		\caption{$\ATV^+$}
	\end{subfigure}
	\begin{subfigure}[b]{0.19\textwidth}
		\includegraphics[width=\textwidth]{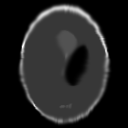}
		\caption{LDDMM}
	\end{subfigure}
	\begin{subfigure}[b]{0.19\textwidth}
		\includegraphics[width=\textwidth]{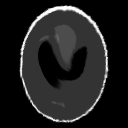}
		\caption{TBIR}
	\end{subfigure}
	
	\begin{subfigure}[b]{0.19\textwidth}
		\includegraphics[width=\textwidth]{figures/colorbar2.png}
		\caption{}
	\end{subfigure}
	\begin{subfigure}[b]{0.19\textwidth}
		\includegraphics[width=\textwidth]{figures/occupy.png}
		\caption{}
	\end{subfigure}
	\begin{subfigure}[b]{0.19\textwidth}
		\includegraphics[width=\textwidth]{figures/shepp/shepp_9_pictures/shepp_9_TV/shepp_9_TV_error.png}
		\caption{$\ATV^+$ error}
	\end{subfigure}
	\begin{subfigure}[b]{0.19\textwidth}
		\includegraphics[width=\textwidth]{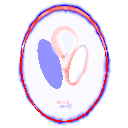}
		\caption{LDDMM error}
	\end{subfigure}
	\begin{subfigure}[b]{0.19\textwidth}
		\includegraphics[width=\textwidth]{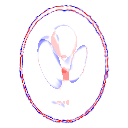}
		\caption{TBIR error}
	\end{subfigure}
	
	\begin{subfigure}[b]{0.19\textwidth}
		\includegraphics[width=\textwidth]{figures/occupy.png}
		\caption{}
	\end{subfigure}
	\begin{subfigure}[b]{0.19\textwidth}
		\includegraphics[width=\textwidth]{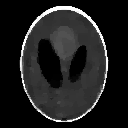}
		\caption{OT-ATV}
	\end{subfigure}
	\begin{subfigure}[b]{0.19\textwidth}
		\includegraphics[width=\textwidth]{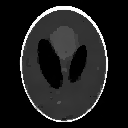}
		\caption{OT-WATV$_1$}
	\end{subfigure}
	\begin{subfigure}[b]{0.19\textwidth}
		\includegraphics[width=\textwidth]{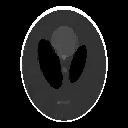}
		\caption{OT-WATV$_2$}
	\end{subfigure}
	\begin{subfigure}[b]{0.19\textwidth}
		\includegraphics[width=\textwidth]{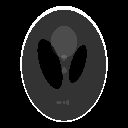}
		\caption{OT-WATV$_3$}
	\end{subfigure}
	
	\begin{subfigure}[b]{0.19\textwidth}
		\includegraphics[width=\textwidth]{figures/colorbar2.png}
		\caption{}
	\end{subfigure}
	\begin{subfigure}[b]{0.19\textwidth}
		\includegraphics[width=\textwidth]{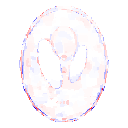}
		\caption{OT-ATV error}
	\end{subfigure}
	\begin{subfigure}[b]{0.19\textwidth}
		\includegraphics[width=\textwidth]{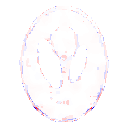}
		\caption{OT-WATV$_1$ error}
	\end{subfigure}
	\begin{subfigure}[b]{0.19\textwidth}
		\includegraphics[width=\textwidth]{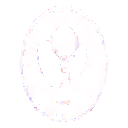}
		\caption{OT-WATV$_2$ error}
	\end{subfigure}
	\begin{subfigure}[b]{0.19\textwidth}
		\includegraphics[width=\textwidth]{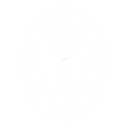}
		\caption{OT-WATV$_3$ error}
	\end{subfigure}
	
	\caption{The reconstructions of $\ATV^+$, LDDMM, TBIR, OT-ATV, OT-WATV$_1$, OT-WATV$_2$ and OT-WATV$_3$ on image \textit{shepp} when the number of projection angles is 9, and the template is changed. The even rows exhibit differences from the ground truth (blue indicates overestimation and red indicates underestimation). The top-left image shows the template used in this experiment. The model parameters are chosen as follows: $\ATV^+$: $\alpha = 0.002$ ; LDDMM: $\sigma = 2, \alpha = 10^{-6}$; TBIR: $\alpha = [0.5, 10]$; OT-ATV:$r = 10$; OT-WATV$_1$: $r = 10, \lambda = 110,\gamma = 5$; OT-WATV$_2$: $r = 10, \lambda = 200, \gamma = 5$; OT-WATV$_3$: $r = 10, \lambda = 0.002$. For OT-ATV and OT-WATV models, the initializations $\alpha_1(x) = \alpha_2(x) = 0.001$.}
	\label{fig:shepp2_results}
\end{figure}

\begin{figure}[htbp]
	\centering
	\begin{subfigure}[b]{0.19\textwidth}
		\includegraphics[width=\textwidth]{figures/targetandtemplate/NCAT_template2.png}
		\caption{Template}
	\end{subfigure}
	\begin{subfigure}[b]{0.19\textwidth}
		\includegraphics[width=\textwidth]{figures/targetandtemplate/NCAT_target.png}
		\caption{ground truth}
	\end{subfigure}
	\begin{subfigure}[b]{0.19\textwidth}
		\includegraphics[width=\textwidth]{figures/NCAT/NCAT_8_pictures/NCAT_8_TV/NCAT_8_TV.png}
		\caption{$\ATV^+$}
	\end{subfigure}
	\begin{subfigure}[b]{0.19\textwidth}
		\includegraphics[width=\textwidth]{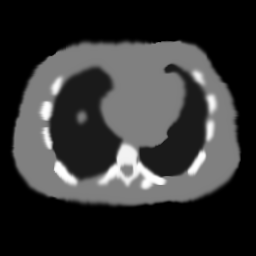}
		\caption{LDDMM}
	\end{subfigure}
	\begin{subfigure}[b]{0.19\textwidth}
		\includegraphics[width=\textwidth]{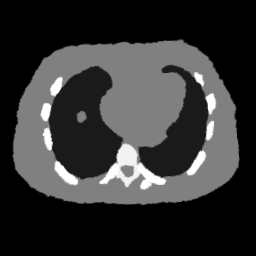}
		\caption{TBIR}
	\end{subfigure}
	
	\begin{subfigure}[b]{0.19\textwidth}
		\includegraphics[width=\textwidth]{figures/colorbar2.png}
		\caption{}
	\end{subfigure}
	\begin{subfigure}[b]{0.19\textwidth}
		\includegraphics[width=\textwidth]{figures/occupy.png}
		\caption{}
	\end{subfigure}
	\begin{subfigure}[b]{0.19\textwidth}
		\includegraphics[width=\textwidth]{figures/NCAT/NCAT_8_pictures/NCAT_8_TV/NCAT_8_TV_error.png}
		\caption{$\ATV^+$ error}
	\end{subfigure}
	\begin{subfigure}[b]{0.19\textwidth}
		\includegraphics[width=\textwidth]{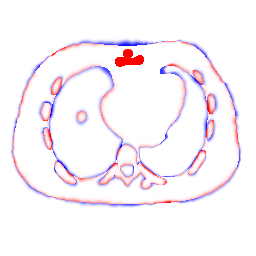}
		\caption{LDDMM error}
	\end{subfigure}
	\begin{subfigure}[b]{0.19\textwidth}
		\includegraphics[width=\textwidth]{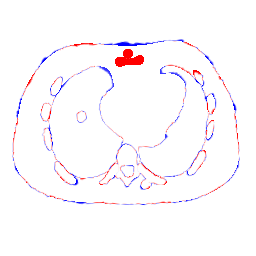}
		\caption{TBIR error}
	\end{subfigure}
	
	\begin{subfigure}[b]{0.19\textwidth}
		\includegraphics[width=\textwidth]{figures/occupy.png}
		\caption{}
	\end{subfigure}
	\begin{subfigure}[b]{0.19\textwidth}
		\includegraphics[width=\textwidth]{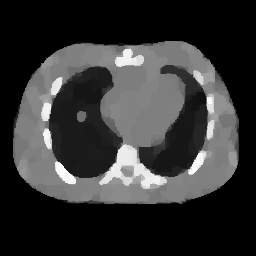}
		\caption{OT-ATV}
	\end{subfigure}
	\begin{subfigure}[b]{0.19\textwidth}
		\includegraphics[width=\textwidth]{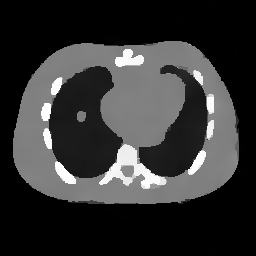}
		\caption{OT-WATV$_1$}
	\end{subfigure}
	\begin{subfigure}[b]{0.19\textwidth}
		\includegraphics[width=\textwidth]{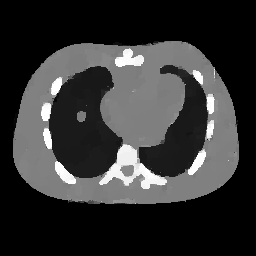}
		\caption{OT-WATV$_2$}
	\end{subfigure}
	\begin{subfigure}[b]{0.19\textwidth}
		\includegraphics[width=\textwidth]{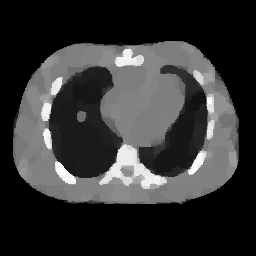}
		\caption{OT-WATV$_3$}
	\end{subfigure}
	
	\begin{subfigure}[b]{0.19\textwidth}
		\includegraphics[width=\textwidth]{figures/colorbar2.png}
		\caption{}
	\end{subfigure}
	\begin{subfigure}[b]{0.19\textwidth}
		\includegraphics[width=\textwidth]{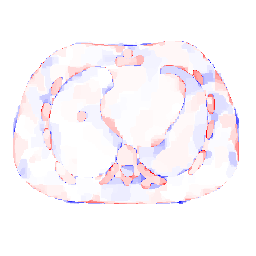}
		\caption{OT-ATV error}
	\end{subfigure}
	\begin{subfigure}[b]{0.19\textwidth}
		\includegraphics[width=\textwidth]{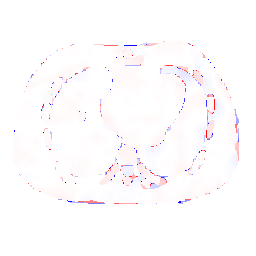}
		\caption{OT-WATV$_1$ error}
	\end{subfigure}
	\begin{subfigure}[b]{0.19\textwidth}
		\includegraphics[width=\textwidth]{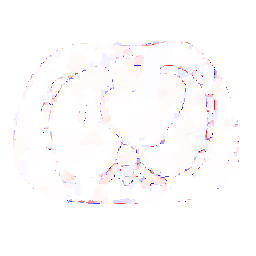}
		\caption{OT-WATV$_2$ error}
	\end{subfigure}
	\begin{subfigure}[b]{0.19\textwidth}
		\includegraphics[width=\textwidth]{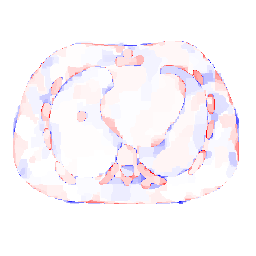}
		\caption{OT-WATV$_3$ error}
	\end{subfigure}
	
	\caption{The reconstructions of $\ATV^+$, LDDMM, TBIR, OT-ATV, OT-WATV$_1$, OT-WATV$_2$ and OT-WATV$_3$ on \textit{NCAT} when the number of projection angles is 8, and the template is changed. The even rows exhibit differences from the ground truth (blue indicates overestimation and red indicates underestimation). The top-left image shows the template used in this experiment. The model parameters are chosen as follows: $\ATV^+$: $\alpha = 0.002$; LDDMM: $\sigma = 2, \alpha = 10^{-6}$; TBIR: $\alpha = [0.5, 10] $; OT-ATV: $r = 10$; OT-WATV$_1$: $r = 10, \lambda = 800,\gamma = 5$; OT-WATV$_2$: $r = 10, \lambda = 80, \gamma = 70$; OT-WATV$_3$: $r = 10,\lambda = 0.01$. For OT-ATV and OT-WATV models, the initializations $\alpha_1(x) = \alpha_2(x) = 0.01$.}
	\label{fig:NCAT2_results}
\end{figure}

\begin{figure}[htbp]
	\centering
	\begin{subfigure}[b]{0.19\textwidth}
		\includegraphics[width=\textwidth]{figures/targetandtemplate/shepp_template_noise.png}
		\caption{Template}
	\end{subfigure}
	\begin{subfigure}[b]{0.19\textwidth}
		\includegraphics[width=\textwidth]{figures/targetandtemplate/shepp_target.png}
		\caption{ground truth}
	\end{subfigure}
	\begin{subfigure}[b]{0.19\textwidth}
		\includegraphics[width=\textwidth]{figures/shepp/shepp_9_pictures/shepp_9_TV/shepp_9_TV.png}
		\caption{$\ATV^+$}
	\end{subfigure}
	\begin{subfigure}[b]{0.19\textwidth}
		\includegraphics[width=\textwidth]{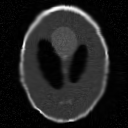}
		\caption{LDDMM}
	\end{subfigure}
	\begin{subfigure}[b]{0.19\textwidth}
		\includegraphics[width=\textwidth]{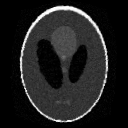}
		\caption{TBIR}
	\end{subfigure}
	
	\begin{subfigure}[b]{0.19\textwidth}
		\includegraphics[width=\textwidth]{figures/colorbar2.png}
		\caption{}
	\end{subfigure}
	\begin{subfigure}[b]{0.19\textwidth}
		\includegraphics[width=\textwidth]{figures/occupy.png}
		\caption{}
	\end{subfigure}
	\begin{subfigure}[b]{0.19\textwidth}
		\includegraphics[width=\textwidth]{figures/shepp/shepp_9_pictures/shepp_9_TV/shepp_9_TV_error.png}
		\caption{$\ATV^+$ error}
	\end{subfigure}
	\begin{subfigure}[b]{0.19\textwidth}
		\includegraphics[width=\textwidth]{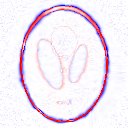}
		\caption{LDDMM error}
	\end{subfigure}
	\begin{subfigure}[b]{0.19\textwidth}
		\includegraphics[width=\textwidth]{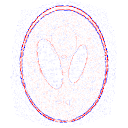}
		\caption{TBIR error}
	\end{subfigure}
	
	\begin{subfigure}[b]{0.19\textwidth}
		\includegraphics[width=\textwidth]{figures/occupy.png}
		\caption{}
	\end{subfigure}
	\begin{subfigure}[b]{0.19\textwidth}
		\includegraphics[width=\textwidth]{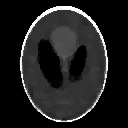}
		\caption{OT-ATV}
	\end{subfigure}
	\begin{subfigure}[b]{0.19\textwidth}
		\includegraphics[width=\textwidth]{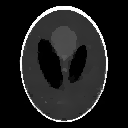}
		\caption{OT-WATV$_1$}
	\end{subfigure}
	\begin{subfigure}[b]{0.19\textwidth}
		\includegraphics[width=\textwidth]{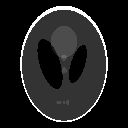}
		\caption{OT-WATV$_2$}
	\end{subfigure}
	\begin{subfigure}[b]{0.19\textwidth}
		\includegraphics[width=\textwidth]{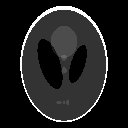}
		\caption{OT-WATV$_3$}
	\end{subfigure}
	
	\begin{subfigure}[b]{0.19\textwidth}
		\includegraphics[width=\textwidth]{figures/colorbar2.png}
		\caption{}
	\end{subfigure}
	\begin{subfigure}[b]{0.19\textwidth}
		\includegraphics[width=\textwidth]{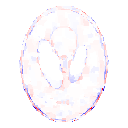}
		\caption{OT-ATV error}
	\end{subfigure}
	\begin{subfigure}[b]{0.19\textwidth}
		\includegraphics[width=\textwidth]{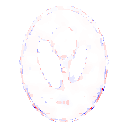}
		\caption{OT-WATV$_1$ error}
	\end{subfigure}
	\begin{subfigure}[b]{0.19\textwidth}
		\includegraphics[width=\textwidth]{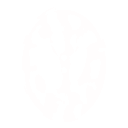}
		\caption{OT-WATV$_2$ error}
	\end{subfigure}
	\begin{subfigure}[b]{0.19\textwidth}
		\includegraphics[width=\textwidth]{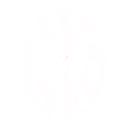}
		\caption{OT-WATV$_3$ error}
	\end{subfigure}
	
	\caption{The reconstructions of $\ATV^+$, LDDMM, TBIR, OT-ATV, OT-WATV$_1$, OT-WATV$_2$ and OT-WATV$_3$ on image \textit{shepp} when the number of projection angles is 9, and the template is changed. The even rows exhibit differences from the ground truth (blue indicates overestimation and red indicates underestimation). The top-left image shows the template used in this experiment. The model parameters are chosen as follows: $\ATV^+$: $\alpha = 0.002$ ; LDDMM: $\sigma = 2, \alpha = 10^{-6}$; TBIR: $\alpha = [0.5, 10]$; OT-ATV:$r = 10$; OT-WATV$_1$: $r = 10, \lambda = 110,\gamma = 5$; OT-WATV$_2$: $r = 10, \lambda = 200, \gamma = 5$; OT-WATV$_3$: $r = 10, \lambda = 0.002$. For OT-ATV and OT-WATV models, the initializations $\alpha_1(x) = \alpha_2(x) = 0.001$.}
	\label{fig:shepp3_results}
\end{figure}

The quantitative results obtained using the new templates are listed in Table~\ref{tab:template2_results}, and the corresponding reconstructed images are displayed in Figures~\ref{fig:shepp2_results}, \ref{fig:NCAT2_results} and \ref{fig:shepp3_results}. For the case of the first new template of \textit{shepp}, when the template topology changes, the results of LDDMM and TBIR are significantly affected. TBIR attempts to reconstruct a single black region into two distinct structures as required, but fails to do so, resulting in suboptimal performance. Our proposed OT-WATV models can reconstruct the main structure well with edge preservation, especially for OT-WATV$_3$, which is close to ground truth. As shown in Table ~\ref{tab:template2_results}, compared with $\ATV^+$, the OT-ATV model improves PSNR by approximately 1.8 and SSIM by about 0.018, and the subsequent OT-WATV models further enhance the reconstruction. For the case of \textit{NCAT}, neither LDDMM nor TBIR recovers the missing regions, thereby compromising the structural integrity and accuracy of the final reconstruction. These two diffeomorphic methods are heavily affected by topology changes, while our proposed models perform consistently compared with the case of unchanged template topology, with only slight degradation. In the experiment involving the intensity change \textit{shepp} template, our proposed models are robust to intensity changes. Compared with the results using the standard template, the PSNR and SSIM of the OT-ATV show a slight decline; however, it still achieves complete reconstruction after weight adjustment. Notably, the reconstructions of OT-WATV$_2$ and OT-WATV$_3$ are essentially consistent with those of the standard template, achieving near-perfect reconstruction. In contrast, the LDDMM and TBIR methods are affected by intensity changes of the template. As shown in Figure \ref{fig:shepp3_results}, although the intensity changes do not destroy the primary structure of the template, these two topology-preserving methods rely on deforming the template image, thereby preserving the template noise in the final reconstructed images, leading to a substantial drop in the evaluation metric.

\begin{table}[!htbp]
	\centering
	\caption{The reconstruction results of $\ATV^+$, LDDMM, TBIR, OT-ATV, OT-WATV$_1$, OT-WATV$_2$ and OT-WATV$_3$ on \textit{shepp} and \textit{NCAT} images when the template has been changed.}
	\resizebox{\linewidth}{!}{
		\begin{tabular}{c c c c c c c c c c}
			\toprule
			picture & angles & & \multicolumn{1}{c}{$\ATV^+$} & LDDMM & TBIR & OT-ATV & OT-WATV$_1$ & OT-WATV$_2$ & OT-WATV$_3$ \\
			\midrule
			\multirow{2}{*}{\makecell{\textit{shepp} \\ (first new template)}} 
			& \multirow{2}{*}{9} 
			& PSNR    & 26.62  & 18.08  & 22.25 & 28.36  & 31.68  & 38.25  & \textbf{59.43} \\
			&  & SSIM & 0.9216 & 0.7415 & 0.8902 & 0.9394 & 0.9665 & 0.9865 & \textbf{0.9998} \\
			\midrule
			\multirow{2}{*}{\textit{NCAT}} 
			& \multirow{2}{*}{8} 
			& PSNR    & 26.23    &  22.85 &  23.91 & 26.66  & 29.69  & \textbf{30.26}  & 26.78 \\
			&  & SSIM & 0.9204   &  0.8796   &  0.9239 & 0.9268 & \textbf{0.9696} & 0.9692 & 0.9264 \\
			\midrule
			\multirow{2}{*}{\makecell{\textit{shepp} \\ (second new template)}} 
			& \multirow{2}{*}{9} 
			& PSNR    & 26.62  & 18.99  & 24.08 & 28.92 & 31.78  & 77.55  & \textbf{62.18} \\
			&  & SSIM & 0.9216 & 0.5662 & 0.7778 & 0.9440 & 0.9697 & 1.0000 & \textbf{0.9999} \\
			\bottomrule
		\end{tabular}%
	}\\[3pt]
	\raggedright
	{\footnotesize \textit{Note:} Bold values indicate the highest scores in each row.}
	\label{tab:template2_results}
\end{table}

\section{Conclusion}
In this paper, we propose a variational model that integrates optimal transport with WATV regularization for sparse-view CT reconstruction. We establish the existence and stability of minimizers for the proposed model and develop a primal–dual algorithm for numerical computation, in which the WATV term is efficiently handled through an alternating update strategy, yielding good performance. A key advantage of our formulation is that using the \(L^1\)-Wasserstein distance avoids the variable coupling inherent in the \(L^2\)-Wasserstein formulation, thereby significantly accelerating optimization. Compared with existing template-deformation-based CT reconstruction methods, our model does not impose strict topological constraints on the template image; satisfactory reconstructions can still be achieved even when the template and target images exhibit topological differences. Future work possibly includes accelerating the numerical algorithm and extending this optimal transport framework to 3D tomography data. In addition, developing a template-based reconstruction model for broader phantoms (not piecewise constant) or real data is worth studying.

\bibliographystyle{abbrv}
\bibliography{reference_abb}

\end{document}